\documentclass[12pt,oneside]{amsart}

\pdfoutput=1

\usepackage[section]{placeins}
\usepackage[margin=1in]{geometry}
\usepackage{xcolor}
\usepackage{graphicx}
\usepackage{amssymb}
\usepackage{tikz}
\usepackage{latexsym}
\usepackage{epsfig}
\usepackage{enumitem}
\usepackage{multicol}
\usepackage{wasysym}
\usepackage{amsmath}
\usepackage{amsthm}
\usepackage{amscd}
\usepackage{multirow}
\usepackage{rotating}
\usepackage{pdflscape}
\usepackage{float}
\usepackage{comment}

\usepackage[colorlinks,citecolor=red,pagebackref,hypertexnames=false]{hyperref}
\hypersetup{
  colorlinks = true,
  citecolor=red,
  linkcolor  = red
}

\setlist{itemsep=.06125in}
\restylefloat{table}
\numberwithin{equation}{section}

\theoremstyle{plain}
\newtheorem{theorem}{Theorem}[section]
\newtheorem{lemma}[theorem]{Lemma}
\newtheorem{corollary}[theorem]{Corollary}
\newtheorem{proposition}[theorem]{Proposition}

\theoremstyle{definition}
\newtheorem{definition}[theorem]{Definition}

\theoremstyle{remark}
\newtheorem{remark}[theorem]{Remark}

\date{September 24, 2026}

\author{A. Iosevich}
\address{Department of Mathematics, University of Rochester, Rochester, NY, USA}
\email{iosevich@gmail.com}
\author{J. Morales}
\address{Department of Mathematics, University of Rochester, Rochester, NY, USA}
\email{jmoral27@ur.rochester.edu}
\author{A. Sant}
\address{Department of Mathematics, University of Rochester, Rochester, NY, USA}
\email{asant2@ur.rochester.edu}

\thanks{A. I. was supported in part by the National Science Foundation under grant DMS-2154232.}

\title{Radial incidence estimates for dot products over finite residue rings}

\begin{document}

\begin{abstract}
Let $N\geq2$, let $E$ be a nonempty subset of $\mathbb Z_N^d$, and let $\Pi(E)=\{x\cdot y:x,y\in E\}$ be its set of dot products. We prove that
$$|\Pi(E)|\geq\frac{N}{1+\frac{N^{2d}\beta_d(N)}{|E|^2}},$$
where $\beta_d(N)$ is the sum of $\frac{\varphi(M)}{M^d}$ over the divisors $M>1$ of $N$, and that the same lower bound holds for the average over $x\in E$ of the number of dot products pinned at $x$. The proof follows the points of $E$ that lie on a common line through the origin after reduction modulo each divisor of $N$, and we apply the resulting estimate to $A\cdot A+A\cdot A$. For a fixed target $t$, a second estimate treats the prime divisors of $N$ that divide $t$ differently from those that do not. It applies to even moduli and refines the divisor factors in the covering theorems of Vinh and of Nguyen Van The and Vinh. For $N=p^\ell$ it yields an elementary proof of the uniform unit-covering scale obtained by Nica for odd $p$, together with a bound for $p=2$. Over odd prime powers the exponent for a positive proportion of dot products is sharp in odd dimensions, and the exponent for covering the whole ring is sharp in every dimension $d\geq3$.
\end{abstract}

\subjclass[2020]{Primary 42B05, 11B30; Secondary 05D99, 11T23}
\keywords{dot products, finite Fourier analysis, residue rings, radial multiplicity, line concentration, incidence estimates, Ramanujan sums, Erd\H{o}s-type problems}
\maketitle

\section{Introduction}

How large must a subset of $\mathbb Z_N^d$ be before it determines many dot products, and when does it determine every unit, or every element of the ring? We prove bounds for all three questions that keep track of the divisor structure of $N$. They hold for every modulus, even moduli included, and for arbitrary sets.

Throughout the paper $N\geq2$, $d\geq1$ and $\mathbb Z_N=\mathbb Z/N\mathbb Z$, and sets whose cardinalities appear in denominators are tacitly assumed to be nonempty. For $E\subset\mathbb Z_N^d$ we put
$$\Pi(E)=\{x\cdot y:x,y\in E\}$$
and, for $t\in\mathbb Z_N$,
$$\nu(t)=|\{(x,y)\in E\times E:x\cdot y=t\}|,$$
where $x\cdot y=x_1y_1+\cdots+x_dy_d$ is computed modulo $N$. We write $\mathbb Z_M^*$ for the group of units of $\mathbb Z_M$ and $\varphi(M)=|\mathbb Z_M^*|$ for Euler's totient function, and we set
$$\beta_d(N)=\sum_{\substack{M\mid N\\M>1}}\frac{\varphi(M)}{M^d}.$$
Our first result is an explicit lower bound for the number of dot products.

\begin{theorem}[Cardinality-only lower bound]\label{thm:cardinality-lower}
Let $N\geq2$, let $d\geq1$, and let $\emptyset\neq E\subset\mathbb Z_N^d$. Then
\begin{equation}\label{eq:second-moment-cardinality}
\sum_{t\in\mathbb Z_N}\nu(t)^2\leq\frac{|E|^4}{N}+|E|^2N^{2d-1}\beta_d(N),
\end{equation}
and
\begin{equation}\label{eq:Pi-lower-main}
|\Pi(E)|\geq\frac{N}{1+\frac{N^{2d}\beta_d(N)}{|E|^2}}.
\end{equation}
\end{theorem}

In particular, $|\Pi(E)|\geq\frac{N}{2}$ as soon as $|E|\geq N^d\sqrt{\beta_d(N)}$. For a prime $p$ this threshold equals $\sqrt{(p-1)p^d}$, while for $N=p^\ell$ and $d\geq2$ it is comparable, with constants independent of $\ell$, to
$$N^dp^{-\frac{d-1}{2}}=N^{d-\frac{d-1}{2\ell}}.$$
In odd dimensions the power $\frac{d-1}{2}$ cannot be improved in general, as the construction in Proposition \ref{prop:odd-obstruction} shows.

At the same scale every unit occurs over a prime power ring. Covert, Iosevich and Pakianathan \cite{CIP12} proved this for odd $p$ with an extra factor $\ell$, and Nica \cite{Nica17} removed that factor. The estimate below is obtained by adding up the contributions of the individual powers of $p$, and its proof works for $p=2$ as well.

\begin{theorem}[Unit covering over prime powers]\label{thm:prime-power-units}
Let $p$ be a prime, let $\ell\geq1$ and $q=p^\ell$, let $d\geq2$, let $E\subset\mathbb Z_q^d$, and let $t\in\mathbb Z_q^*$. Then
\begin{equation}\label{eq:prime-power-units-error}
\left|\nu(t)-\frac{|E|^2}{q}\right|\leq|E|q^{d-1}\sqrt{1-\frac{1}{p}}\sum_{j=1}^{\ell}p^{-j\frac{d-1}{2}}.
\end{equation}
Consequently, $\mathbb Z_q^*\subset\Pi(E)$ whenever
\begin{equation}\label{eq:prime-power-units-covering}
|E|>q^d\sqrt{1-\frac{1}{p}}\sum_{j=1}^{\ell}p^{-j\frac{d-1}{2}}.
\end{equation}
The threshold in \eqref{eq:prime-power-units-covering} is smaller than
\begin{equation}\label{eq:prime-power-units-constant}
\frac{\sqrt{1-\frac{1}{p}}}{1-p^{-\frac{d-1}{2}}}q^{d-\frac{d-1}{2\ell}},
\end{equation}
and the constant in \eqref{eq:prime-power-units-constant} is at most $\sqrt{\frac{\sqrt{3}+1}{\sqrt{3}-1}}<2$ for every odd prime $p$ and every $d\geq2$.
\end{theorem}

For a general modulus the answer depends on which prime divisors of $N$ divide the target $t$. We write $p^a\Vert N$ if $p^a$ divides $N$ and $p^{a+1}$ does not.

\begin{theorem}[Pointwise estimate over an arbitrary modulus]\label{thm:Euler-pointwise}
Let $N\geq2$, $d\geq2$, $E\subset\mathbb Z_N^d$ and $t\in\mathbb Z_N$. For each prime power $p^a\Vert N$ put
$$\epsilon_{p^a}(t)=\sum_{j=1}^{a}p^{-j\frac{d-1}{2}}$$
if $p\nmid t$, and
$$\epsilon_{p^a}(t)=\sum_{j=1}^{a}\frac{\varphi(p^j)}{p^{\frac{jd}{2}}}$$
if $p\mid t$. Then
\begin{equation}\label{eq:Euler-pointwise}
\left|\nu(t)-\frac{|E|^2}{N}\right|\leq|E|N^{d-1}\left[\prod_{p^a\Vert N}(1+\epsilon_{p^a}(t))-1\right].
\end{equation}
\end{theorem}

We record two consequences of these pointwise methods. Let $p_0(N)$ denote the least prime divisor of $N$ and $\tau(N)$ the number of its positive divisors. If $d\geq2$ and
$$|E|>(\tau(N)-1)\frac{N^d}{p_0(N)^{\frac{d-1}{2}}},$$
then $\mathbb Z_N^*\subset\Pi(E)$ by Corollary \ref{cor:unit-covering-general}. This sharpens the arithmetic factor in the unit-covering theorem of Vinh \cite{Vinh15} and removes its restriction to sufficiently large odd moduli. To reach every element of the ring we use the divisor sum
$$\gamma_d(N)=\sum_{\substack{M\mid N\\M>1}}\frac{\varphi(M)}{M^{\frac{d}{2}}},$$
and Corollary \ref{cor:pointwise-cardinality} shows that $\Pi(E)=\mathbb Z_N$ whenever $|E|>N^d\gamma_d(N)$. The sum $\gamma_d(N)$ replaces the factor $\tau(N)p_0(N)^{-\frac{d-2}{2}}$ in the whole-ring theorem of Nguyen Van The and Vinh \cite{TheVinh22}, and for $N=p^\ell$ and $d\geq3$ it removes their factor $\ell+1$. Proposition \ref{prop:all-dim-sharpness} shows that the resulting power of $p$ is sharp for every odd prime $p$ and every $d\geq3$.

\subsection{The radial estimate}

The bounds above depend only on the cardinality of $E$, but the estimate behind them is sensitive to the way the points of $E$ are distributed along lines through the origin. Over a field every nonzero scalar acts invertibly, and the relevant quantity is the number of points of $E$ on a punctured line through the origin, that is, a line with the origin removed. Over $\mathbb Z_N$ multiplication by a nonunit can send many points to one, and we account for this by counting representations,
$$\rho_E(k)=|\{(s,x)\in(\mathbb Z_N\setminus\{0\})\times E:sx=k\}|.$$
We normalize the Fourier transform of a function $f:\mathbb Z_N^d\to\mathbb C$ by
$$\widehat f(k)=N^{-d}\sum_{x\in\mathbb Z_N^d}f(x)e^{-\frac{2\pi ix\cdot k}{N}},$$
and we write $1_E$ for the indicator function of $E$.

\begin{theorem}[Radial $L^2$ incidence estimate]\label{thm:radial-L2}
Let $N\geq2$ and let $E\subset\mathbb Z_N^d$. Then
\begin{equation}\label{eq:radial-L2}
\sum_{t\in\mathbb Z_N}\nu(t)^2\leq\frac{|E|^4}{N}+|E|N^{2d-1}\sum_{k\in\mathbb Z_N^d}\rho_E(k)|\widehat{1_E}(k)|^2.
\end{equation}
\end{theorem}

If $N=p$ is prime and $k\neq0$, then $\rho_E(k)=|E\cap l_k|$, where $l_k=\{ak:a\in\mathbb Z_p^*\}$ is the punctured line through $k$, so Theorem \ref{thm:radial-L2} recovers the line term of Hart, Iosevich, Koh and Rudnev \cite{HIKR11}. For composite $N$ we group the scalars according to $\gcd(s,N)$, which produces orbits of the unit groups of the quotient rings $\mathbb Z_M$. Their stabilizers are computed in Proposition \ref{prop:unit-orbit}, and Theorem \ref{thm:line-sensitive} keeps, in addition, the number of pairs of points of $E$ that agree modulo each divisor.

The difference between a line intersection and its largest possible value is visible already over a prime field. A set on a sphere of nonzero radius meets each punctured line in at most two points, so the line estimate reaches the scale $p^{\frac{d}{2}}$ for a positive proportion of dot products, while replacing every line intersection by $p-1$ loses this information. Over a residue ring the same phenomenon occurs at every divisor of $N$.

\subsection{Earlier results}

Hart, Iosevich, Koh and Rudnev \cite{HIKR11} proved a second-moment estimate over finite fields that keeps the intersections of $E$ with punctured lines, and they showed that $\mathbb F_q^*\subset\Pi(E)$ whenever
\begin{equation}\label{eq:intro-field-cover}
|E|>q^{\frac{d+1}{2}}.
\end{equation}
Covert, Iosevich and Pakianathan \cite{CIP12} studied the corresponding problem over $\mathbb Z_q$ with $q=p^\ell$ and $p$ odd, and proved that $\mathbb Z_q^*\subset\Pi(E)$ whenever $|E|\gg\ell q^{d-\frac{d-1}{2\ell}}$. Their argument is pointwise in the target value. It splits the scalar variable according to its $p$-adic valuation and exploits cancellation in sums over the unit group. They also constructed large sets whose dot products contain no units, which shows that zero divisors create an obstruction at a scale determined by the residue field.

Nica \cite[Theorem 1.10]{Nica17} obtained a uniform estimate for two arbitrary nonempty subsets of the free module of rank $d$ over a finite valuation ring of odd residue characteristic. For $\mathbb Z_q$ with $q=p^\ell$ and $A,B\subset\mathbb Z_q^d$, his result states that for every unit $t$,
$$\left||\{(x,y)\in A\times B:x\cdot y=t\}|-\frac{|A||B|}{q}\right|<q^{d-1}p^{-\frac{d-1}{2}}\sqrt{|A||B|}.$$
Taking $A=B=E$ one obtains unit covering at the threshold $q^dp^{-\frac{d-1}{2}}$ with constant one, and since $\varphi(q)=q(1-\frac{1}{p})$, also more than half of the ring for odd $p$. Theorem \ref{thm:prime-power-units} gives a different proof for a single set, and its finite sum records the contribution of each divisor. The estimate \eqref{eq:pinned-average-beta} for pinned dot products, on the other hand, keeps track of the choice of the first point.

Several later papers developed other aspects of the problem over finite rings. Vinh \cite{Vinh15} used spectral graph theory to prove that, for sufficiently large odd $N$, $\mathbb Z_N^*\subset\Pi(E)$ whenever
$$|E|\geq\sqrt{2}\tau(N)\frac{N^d}{p_0(N)^{\frac{d-1}{2}}}.$$
Nguyen Van The and Vinh \cite{TheVinh22} established two further results for odd $N$ that bear directly on ours. Their theorem on dot-product sets, specialized to ordinary dot products, which is the case $k=1$ in their notation, shows that $|\Pi(E)|\gg N$ whenever
\begin{equation}\label{eq:intro-TheVinh-positive}
|E|\gg\sqrt{\tau(N)}\frac{N^d}{p_0(N)^{\frac{d-1}{2}}},
\end{equation}
and their proof \cite[Theorem 5.1]{TheVinh22} yields, more precisely, a positive proportion on average for the pinned sets $\Pi_y(E)=\{x\cdot y:x\in E\}$ with $y\in E$. Their second result \cite[Theorem 2.3]{TheVinh22} is pointwise. If $d>2$ and $N$ is a sufficiently large odd integer, then $\Pi(E)=\mathbb Z_N$ whenever
$$|E|>\tau(N)\frac{N^d}{p_0(N)^{\frac{d-2}{2}}},$$
which for $q=p^\ell$ and $d\geq3$ becomes $|E|>(\ell+1)q^{d-\frac{d-2}{2\ell}}$. Thus their first result is an averaged positive-density statement at the scale of the least prime divisor, while the second covers every residue class, the nonunits included, at a larger threshold.

Lichtin \cite{Lichtin26} recently proved a pointwise asymptotic for the number of pairs with a prescribed unit dot product over $\mathbb Z_{p^\ell}$, uniformly in $\ell$, when $p$ is sufficiently large and $E$ contains no vector all of whose coordinates are divisible by $p$. His density threshold is a constant multiple of $p^{-\frac{d-1}{2}}$, which corresponds to the cardinality scale $q^{d-\frac{d-1}{2\ell}}$.

Our positive-proportion theorem replaces the least-prime-divisor bound in \eqref{eq:intro-TheVinh-positive} by the exact divisor sum $\beta_d(N)$, and Remark \ref{rem:comparison-ring-literature} explains how the same refinement applies to the average pinned second moment. Theorem \ref{thm:prime-power-units} needs no primitivity assumption, holds for every prime, and has a constant independent of $\ell$, while Theorem \ref{thm:Euler-pointwise} combines the prime-power estimates and treats unit and nonunit targets differently at each prime.

The dependence on $N$ is visible already for a proper ideal, since if every coordinate of every point of $E$ is divisible by $3$, then so is every dot product. Section \ref{section:obstructions} develops this obstruction to covering half of the ring and gives the examples that determine the exponents over odd prime powers.

\subsection{Outline of the proofs}

In the second-moment argument we first apply the Cauchy--Schwarz inequality in one of the point variables and then use orthogonality in the target $t$. What remains are the frequencies $sx$, counted with multiplicity, and this proves Theorem \ref{thm:radial-L2}. Sorting the nonzero scalars by their greatest common divisor with $N$ identifies the radial terms in each quotient ring, restricted Parseval converts them into congruence energies, and bounding these quantities by their largest possible values proves Theorem \ref{thm:cardinality-lower}.

\begin{figure}[htbp]
\centering
\begin{tikzpicture}[box/.style={draw, rounded corners, align=center, text width=6cm, inner sep=5pt, font=\small, anchor=north}]
\node[font=\small] at (0,0.55) {averaged over the target};
\node[font=\small] at (7.4,0.55) {at a fixed target};
\node[box] (a1) at (0,0) {Cauchy--Schwarz in $x\in E$,\\ then summation over $t$};
\node[box] (a2) at (0,-1.75) {orthogonality in $t$,\\ frequencies $sx$ weighted by $\rho_E(k)$\\ (Theorem \ref{thm:radial-L2})};
\node[box] (a3) at (0,-4.0) {scalars sorted by $\gcd(s,N)$,\\ lifted unit lines and\\ congruence energies $C_E(M)$\\ (Theorems \ref{thm:line-sensitive} and \ref{thm:cardinality-lower})};
\node[box] (b1) at (7.4,0) {Cauchy--Schwarz in $x$,\\ with $x$ extended to $\mathbb Z_N^d$};
\node[box] (b2) at (7.4,-1.75) {orthogonality in $x$,\\ Ramanujan sums $c_M(t(b-1))$ and\\ radial energies $\Theta_{E,M}(b)$};
\node[box] (b3) at (7.4,-4.0) {sign at unit targets modulo $p^a$,\\ then the Chinese remainder\\ theorem\\ (Theorems \ref{thm:prime-power-units} and \ref{thm:Euler-pointwise})};
\draw[->, thick] (a1.south) -- (a2.north);
\draw[->, thick] (a2.south) -- (a3.north);
\draw[->, thick] (b1.south) -- (b2.north);
\draw[->, thick] (b2.south) -- (b3.north);
\end{tikzpicture}
\caption{The two arguments of the paper. The left column bounds the second moment of $\nu$ and leads to the positive-proportion results, and the right column bounds $\nu(t)$ for a single target and leads to the covering results. Both are organized by the divisors $M$ of $N$ and by the orbits of $\mathbb Z_M^*$ on $\mathbb Z_M^d$.}
\label{fig:roadmap}
\end{figure}
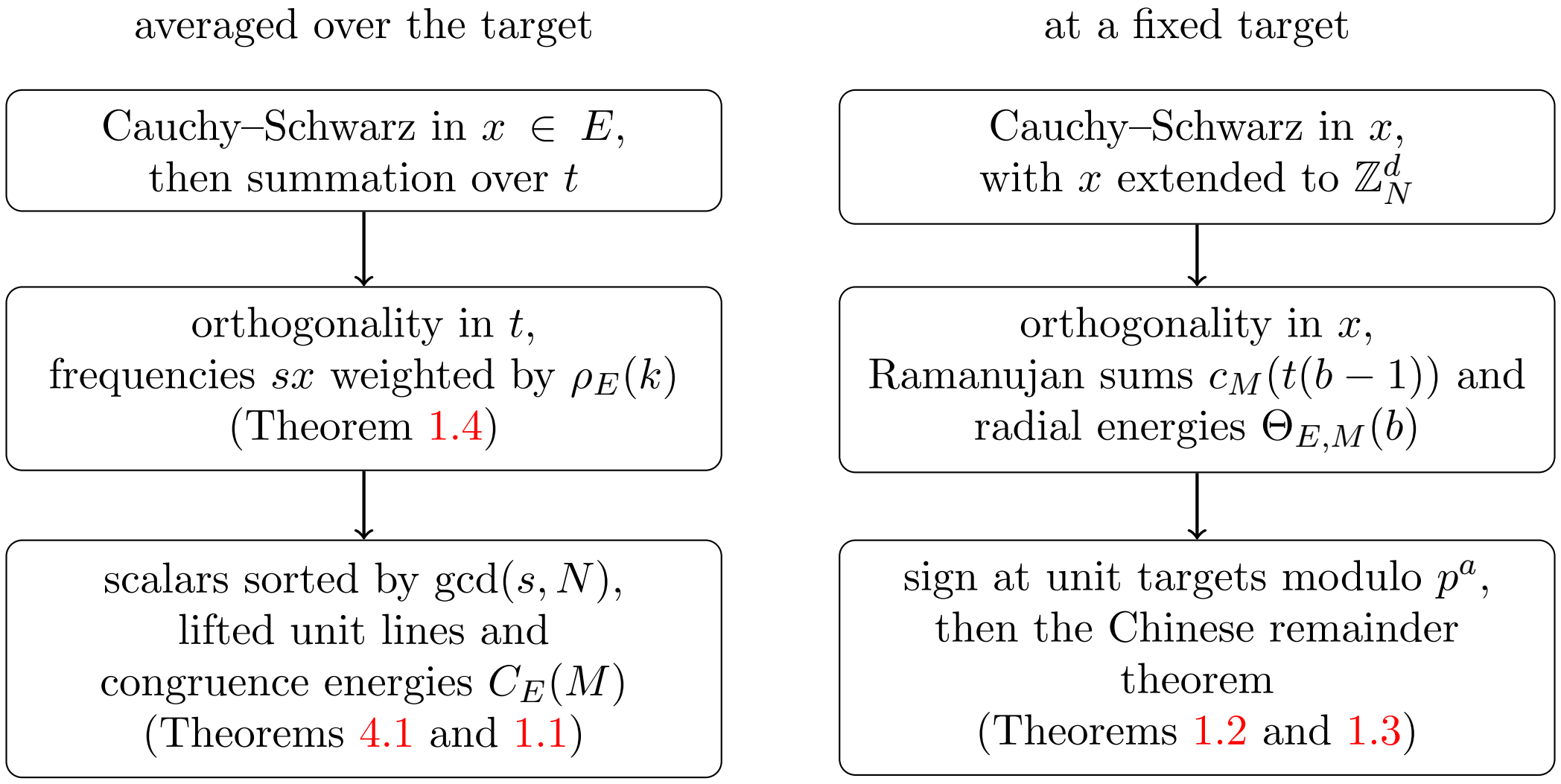

For a fixed target we use orthogonality in the point variable instead. The resulting coefficients are Ramanujan sums, and at a unit target over a prime power ring their off-diagonal terms are nonpositive, so the divisor levels contribute a geometric progression. This proves Theorem \ref{thm:prime-power-units}, and the Chinese remainder theorem then combines the local operator bounds into Theorem \ref{thm:Euler-pointwise}. Figure \ref{fig:roadmap} shows the two routes side by side.

Section \ref{section:preliminaries} collects the Fourier and congruence identities. Sections \ref{section:incidence} and \ref{section:Erdos} contain the second-moment arguments, and Section \ref{section:pointwise} proves the pointwise estimates. In Section \ref{section:product-set} we apply the line estimates to $A\cdot A+A\cdot A$, Section \ref{section:specializations} treats prime and prime-power moduli, and Section \ref{section:obstructions} contains the sharpness examples.

\section{Fourier analysis and reduction multiplicities}
\label{section:preliminaries}

Let $N\geq2$ be an integer, and write $e_N(t)=e^{\frac{2\pi it}{N}}$ for $t\in\mathbb Z_N$. The Fourier transform of $f:\mathbb Z_N^d\to\mathbb C$, normalized as in the introduction, is
$$\widehat f(k)=N^{-d}\sum_{x\in\mathbb Z_N^d}f(x)e_N(-x\cdot k).$$
The inversion formula
$$f(x)=\sum_{k\in\mathbb Z_N^d}\widehat f(k)e_N(x\cdot k)$$
and Parseval's identity
$$\sum_{k\in\mathbb Z_N^d}|\widehat f(k)|^2=N^{-d}\sum_{x\in\mathbb Z_N^d}|f(x)|^2$$
both follow from the orthogonality relation
\begin{equation}\label{eq:orthogonality}
\frac{1}{N}\sum_{s\in\mathbb Z_N}e_N(sa)=\begin{cases}1,&a=0,\\0,&a\neq0.\end{cases}
\end{equation}

For a set $S\subset\mathbb Z_N^d$ we write $1_S$ for its indicator function, so that $1_S(x)=1$ if $x\in S$ and $1_S(x)=0$ otherwise. For every divisor $M$ of $N$, the reduction multiplicity
$$E_M(u)=\sum_{\substack{x\in\mathbb Z_N^d\\x\equiv u\pmod M}}1_E(x),$$
defined for $u\in\mathbb Z_M^d$, counts the points of $E$ that reduce to $u$ modulo $M$. If $D=\frac{N}{M}$, every fiber of the reduction map from $\mathbb Z_N^d$ to $\mathbb Z_M^d$ has $D^d$ elements, and consequently
\begin{equation}\label{eq:reduction-basic}
0\leq E_M(u)\leq D^d\text{ for every }u\in\mathbb Z_M^d,\text{ and }\sum_{u\in\mathbb Z_M^d}E_M(u)=|E|.
\end{equation}
We shall also use the congruence energy
$$C_E(M)=\sum_{u\in\mathbb Z_M^d}E_M(u)^2=|\{(x,y)\in E\times E:x\equiv y\pmod M\}|,$$
and \eqref{eq:reduction-basic} shows that
\begin{equation}\label{eq:congruence-energy-crude}
C_E(M)\leq D^d|E|.
\end{equation}

The following restricted Parseval identity links the Fourier mass of $1_E$ on a divisor submodule with the concentration of $E$ in congruence classes.

\begin{lemma}[Restricted Parseval identity]\label{lem:restricted-Parseval}
Let $M\mid N$ and put $D=\frac{N}{M}$. For $z\in\mathbb Z_M^d$ the element $Dz\in\mathbb Z_N^d$ does not depend on the choice of integer representatives of the coordinates of $z$, and
\begin{equation}\label{eq:restricted-Parseval}
\sum_{z\in\mathbb Z_M^d}|\widehat{1_E}(Dz)|^2=\frac{M^d}{N^{2d}}C_E(M).
\end{equation}
\end{lemma}

\begin{proof}
For $z\in\mathbb Z_M^d$ let
$$\widehat{E_M}^{M}(z)=M^{-d}\sum_{u\in\mathbb Z_M^d}E_M(u)e_M(-z\cdot u)$$
be the Fourier transform of $E_M$ on $\mathbb Z_M^d$. Since $e_N(Dn)=e_M(n)$, and since $e_M(-z\cdot x)$ depends only on the reduction of $x$ modulo $M$, grouping the points of $E$ according to their reductions modulo $M$ shows that
$$\begin{aligned}
\widehat{1_E}(Dz)&=N^{-d}\sum_{x\in\mathbb Z_N^d}1_E(x)e_N(-Dz\cdot x)\\
&=N^{-d}\sum_{u\in\mathbb Z_M^d}E_M(u)e_M(-z\cdot u)=\frac{M^d}{N^d}\widehat{E_M}^{M}(z).
\end{aligned}$$
Parseval's identity on $\mathbb Z_M^d$ states that
$$\sum_{z\in\mathbb Z_M^d}|\widehat{E_M}^{M}(z)|^2=M^{-d}\sum_{u\in\mathbb Z_M^d}E_M(u)^2=M^{-d}C_E(M),$$
and combining the two identities proves \eqref{eq:restricted-Parseval}.
\end{proof}

\begin{corollary}\label{cor:restricted-Parseval-crude}
In the notation of Lemma \ref{lem:restricted-Parseval},
$$\sum_{z\in\mathbb Z_M^d}|\widehat{1_E}(Dz)|^2\leq\frac{|E|}{N^d}.$$
\end{corollary}

\begin{proof}
It suffices to substitute \eqref{eq:congruence-energy-crude} into \eqref{eq:restricted-Parseval} and to use the identity $M^dD^d=N^d$.
\end{proof}

\section{Radial and divisor-line incidence estimates}
\label{section:incidence}

Recall that $\nu(t)$ is the number of pairs $(x,y)\in E\times E$ with $x\cdot y=t$. Over $\mathbb Z_N$, the role of the line multiplicity from the finite-field setting is played by the following representation function.

\begin{definition}[Radial representation function]\label{def:radial-representation}
For $k\in\mathbb Z_N^d$ let
$$\rho_E(k)=\sum_{\substack{s\in\mathbb Z_N\\s\neq0}}\sum_{x\in\mathbb Z_N^d}1_E(x)1_{\{k\}}(sx),$$
so that $\rho_E(k)$ is the number of pairs $(s,x)\in(\mathbb Z_N\setminus\{0\})\times E$ with $sx=k$.
\end{definition}

\begin{proof}[Proof of Theorem \ref{thm:radial-L2}]
For $x\in E$ and $t\in\mathbb Z_N$ let $\nu_x(t)$ be the number of $y\in E$ with $x\cdot y=t$, so that $\nu(t)=\sum_{x\in E}\nu_x(t)$. The Cauchy--Schwarz inequality in $x$ yields $\nu(t)^2\leq|E|\sum_{x\in E}\nu_x(t)^2$, and summing over $t$ we find that $\sum_t\nu(t)^2$ is at most $|E|$ times the number of triples $(x,y,y')\in E\times E\times E$ with $x\cdot(y-y')=0$, that is,
\begin{equation}\label{eq:Cauchy-preliminary}
\sum_{t\in\mathbb Z_N}\nu(t)^2\leq|E|\sum_{x,y,y'}1_E(x)1_E(y)1_E(y')1_{\{0\}}(x\cdot(y-y')).
\end{equation}
We detect the condition $x\cdot(y-y')=0$ by means of \eqref{eq:orthogonality}, which shows that the right-hand side of \eqref{eq:Cauchy-preliminary} equals
$$\begin{aligned}
&\frac{|E|}{N}\sum_{s\in\mathbb Z_N}\sum_{x,y,y'}1_E(x)1_E(y)1_E(y')e_N(sx\cdot(y-y'))\\
&=\frac{|E|}{N}\sum_{s\in\mathbb Z_N}\sum_{x}1_E(x)\left|\sum_{y}1_E(y)e_N(sx\cdot y)\right|^2.
\end{aligned}$$
The term $s=0$ equals $\frac{|E|^4}{N}$. For $s\neq0$ we note that $\sum_y1_E(y)e_N(sx\cdot y)=N^d\widehat{1_E}(-sx)$, and since $1_E$ is real-valued, $|\widehat{1_E}(-sx)|=|\widehat{1_E}(sx)|$. Therefore
\begin{equation}\label{eq:preliminary-L2}
\sum_{t\in\mathbb Z_N}\nu(t)^2\leq\frac{|E|^4}{N}+|E|N^{2d-1}\sum_{\substack{s\in\mathbb Z_N\\s\neq0}}\sum_{x}1_E(x)|\widehat{1_E}(sx)|^2.
\end{equation}
For each $k\in\mathbb Z_N^d$, the coefficient of $|\widehat{1_E}(k)|^2$ in the last double sum is the number of pairs $(s,x)$ with $s\neq0$, $x\in E$ and $sx=k$. This number is $\rho_E(k)$, and \eqref{eq:radial-L2} follows.
\end{proof}

\begin{remark}[The finite-field line multiplicity]\label{rem:rho-prime}
Suppose that $N=p$ is prime. If $k\neq0$, then for every $s\in\mathbb F_p^*$ the equation $sx=k$ has the unique solution $x=s^{-1}k$, and as $s$ runs over $\mathbb F_p^*$ these solutions run through the punctured line $l_k=\{ak:a\in\mathbb F_p^*\}$. Consequently $\rho_E(k)=|E\cap l_k|$ for every $k\neq0$, while $\rho_E(0)=(p-1)1_E(0)$. Since $|\widehat{1_E}(0)|^2=|E|^2p^{-2d}$, the contribution of the origin in Theorem \ref{thm:radial-L2} equals $\frac{p-1}{p}|E|^31_E(0)$. It is cubic in $|E|$, in agreement with the calculation in the proof of the finite-field estimate in \cite{HIKR11}.
\end{remark}

\begin{figure}[htbp]
\centering
\begin{tikzpicture}[scale=0.95]
\foreach \s in {0,...,11} {\draw[gray!40] (0,0) -- ({90-30*\s}:4.3);}
\foreach \r/\m in {0.9/2, 1.6/3, 2.3/4, 3.0/6, 3.7/12} {
  \draw[gray] (0,0) circle (\r);
  \node[fill=white, inner sep=1pt, font=\scriptsize] at (90:\r) {$M=\m$};
}
\fill (0,0) circle (2.2pt);
\node[font=\small, below right] at (0,0) {$0$};
\foreach \s/\r in {6/0.9, 4/1.6, 8/1.6, 3/2.3, 9/2.3, 2/3.0, 10/3.0, 1/3.7, 5/3.7, 7/3.7, 11/3.7} {
  \fill ({90-30*\s}:\r) circle (2.2pt);
  \node[fill=white, inner sep=1pt, font=\small] at ({90-30*\s}:{\r+0.33}) {$\s$};
}
\end{tikzpicture}
\caption{The residues $s$ modulo $12$, sorted by $D=\gcd(s,12)$. Each nonzero residue sits on the ray of the twelve-hour dial that points to $s$ and on the circle labeled $M=\frac{12}{D}$. The residues on that circle are the products $Da$ with $a\in\mathbb Z_M^*$, so the outer circle carries the units and the innermost circle carries only $6$. The center corresponds to $s=0$, the source of the main term.}
\label{fig:strata}
\end{figure}
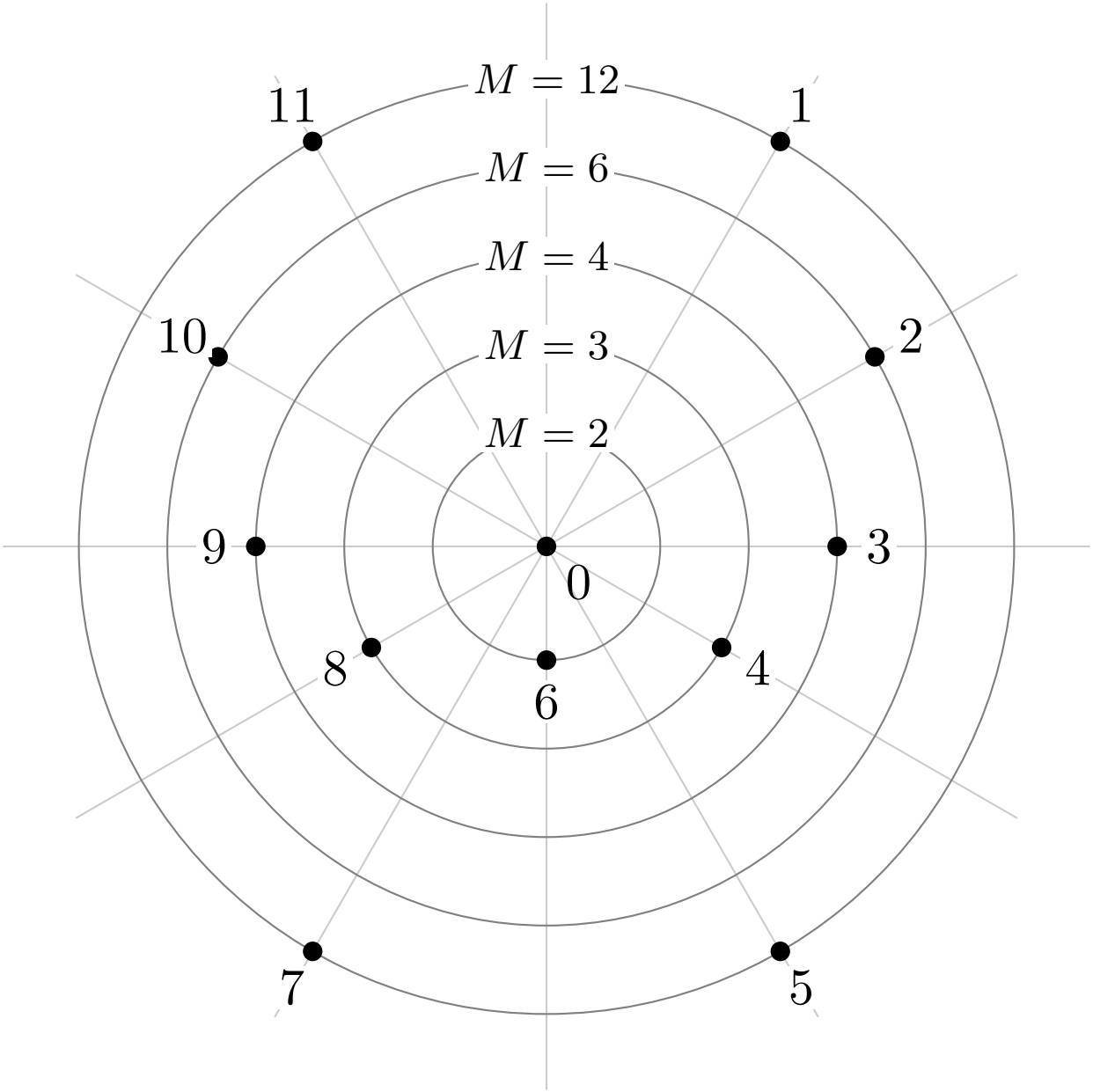

We now decompose the radial multiplicity according to divisor strata, as illustrated in Figure \ref{fig:strata}. For every divisor $M$ of $N$ and every $z\in\mathbb Z_M^d$ let
\begin{equation}\label{eq:Lambda-definition}
\Lambda_{E,M}(z)=\sum_{a\in\mathbb Z_M^*}E_M(az).
\end{equation}

\begin{theorem}[Divisor decomposition]\label{thm:divisor-L2}
Let $N\geq2$ and let $E\subset\mathbb Z_N^d$. Then
\begin{equation}\label{eq:divisor-radial-identity}
\sum_{k\in\mathbb Z_N^d}\rho_E(k)|\widehat{1_E}(k)|^2=\sum_{\substack{M\mid N\\M>1}}\sum_{z\in\mathbb Z_M^d}\Lambda_{E,M}(z)\left|\widehat{1_E}\left(\frac{N}{M}z\right)\right|^2.
\end{equation}
Consequently,
\begin{equation}\label{eq:divisor-L2}
\sum_{t\in\mathbb Z_N}\nu(t)^2\leq\frac{|E|^4}{N}+|E|N^{2d-1}\sum_{\substack{M\mid N\\M>1}}\sum_{z\in\mathbb Z_M^d}\Lambda_{E,M}(z)\left|\widehat{1_E}\left(\frac{N}{M}z\right)\right|^2.
\end{equation}
\end{theorem}

\begin{proof}
We reorganize the double sum in \eqref{eq:preliminary-L2}. Fix $s\neq0$, put $D=\gcd(s,N)$ and $M=\frac{N}{D}$, and note that $M>1$. The residues $s\in\mathbb Z_N$ with $\gcd(s,N)=D$ are precisely the products $s=Da$ with $a\in\mathbb Z_M^*$. This parametrization is legitimate for every $N$, because changing $a$ by a multiple of $M$ changes $Da$ by a multiple of $N$, and $\gcd(Da,DM)=D\gcd(a,M)$. For such a scalar the vector $Dax$ depends only on the reduction of $x$ modulo $M$, and therefore
$$\sum_{\substack{s\in\mathbb Z_N\\\gcd(s,N)=D}}\sum_{x\in\mathbb Z_N^d}1_E(x)|\widehat{1_E}(sx)|^2=\sum_{a\in\mathbb Z_M^*}\sum_{u\in\mathbb Z_M^d}E_M(u)|\widehat{1_E}(Dau)|^2.$$
For each $a\in\mathbb Z_M^*$ multiplication by $a$ permutes $\mathbb Z_M^d$, so the substitution $z=au$ turns the right-hand side into
$$\sum_{z\in\mathbb Z_M^d}\left(\sum_{a\in\mathbb Z_M^*}E_M(a^{-1}z)\right)|\widehat{1_E}(Dz)|^2=\sum_{z\in\mathbb Z_M^d}\Lambda_{E,M}(z)|\widehat{1_E}(Dz)|^2,$$
where we used the fact that inversion permutes $\mathbb Z_M^*$. Summing over the divisors $D<N$, or equivalently over $M>1$, proves \eqref{eq:divisor-radial-identity}, and \eqref{eq:divisor-L2} then follows from Theorem \ref{thm:radial-L2}.
\end{proof}

\begin{figure}[htbp]
\centering
\begin{tikzpicture}[scale=0.68]
\foreach \i in {0,...,8} {
  \node[font=\scriptsize] at (\i,-0.85) {$\i$};
  \node[font=\scriptsize] at (-0.85,\i) {$\i$};
}
\foreach \i in {0,...,8} {\foreach \j in {0,...,8} {\fill[gray!60] (\i,\j) circle (1.5pt);}}
\foreach \i in {1,4,7} {\foreach \j in {2,5,8} {\fill[gray!35] (\i,\j) circle (6pt); \draw (\i,\j) circle (6pt);}}
\foreach \i in {2,5,8} {\foreach \j in {1,4,7} {\fill[gray!35] (\i,\j) circle (6pt); \draw (\i,\j) circle (6pt);}}
\foreach \i/\j in {1/2, 2/4, 4/8, 5/1, 7/5, 8/7} {\fill (\i,\j) circle (6pt);}
\foreach \i/\j in {3/6, 6/3} {\draw[thick] ({\i-0.28},{\j-0.28}) rectangle ({\i+0.28},{\j+0.28});}
\node[font=\small] at (4,-1.6) {$x_1$};
\node[font=\small] at (-1.6,4) {$x_2$};
\end{tikzpicture}
\caption{The plane $\mathbb Z_9^2$. The six black discs form the orbit $\mathcal O_9(z)=l_{9,z}$ of $z=(1,2)$ under $\mathbb Z_9^*$. Together with the shaded discs they form the lifted line $l_{3,z}$, which consists of the eighteen points whose reduction modulo $3$ lies in $\mathcal O_3(z)=\{(1,2),(2,1)\}$, so the unit line modulo $9$ sits inside the lifted line modulo $3$. The two squares form the orbit of $w=(3,6)$ under $\mathbb Z_9^*$. Here $h_9(w)=3$, and each point of this orbit is hit by $\kappa_9(w)=3$ units, since $a\in\{1,4,7\}$ fix $w$ and $a\in\{2,5,8\}$ send it to $(6,3)$.}
\label{fig:lifted}
\end{figure}
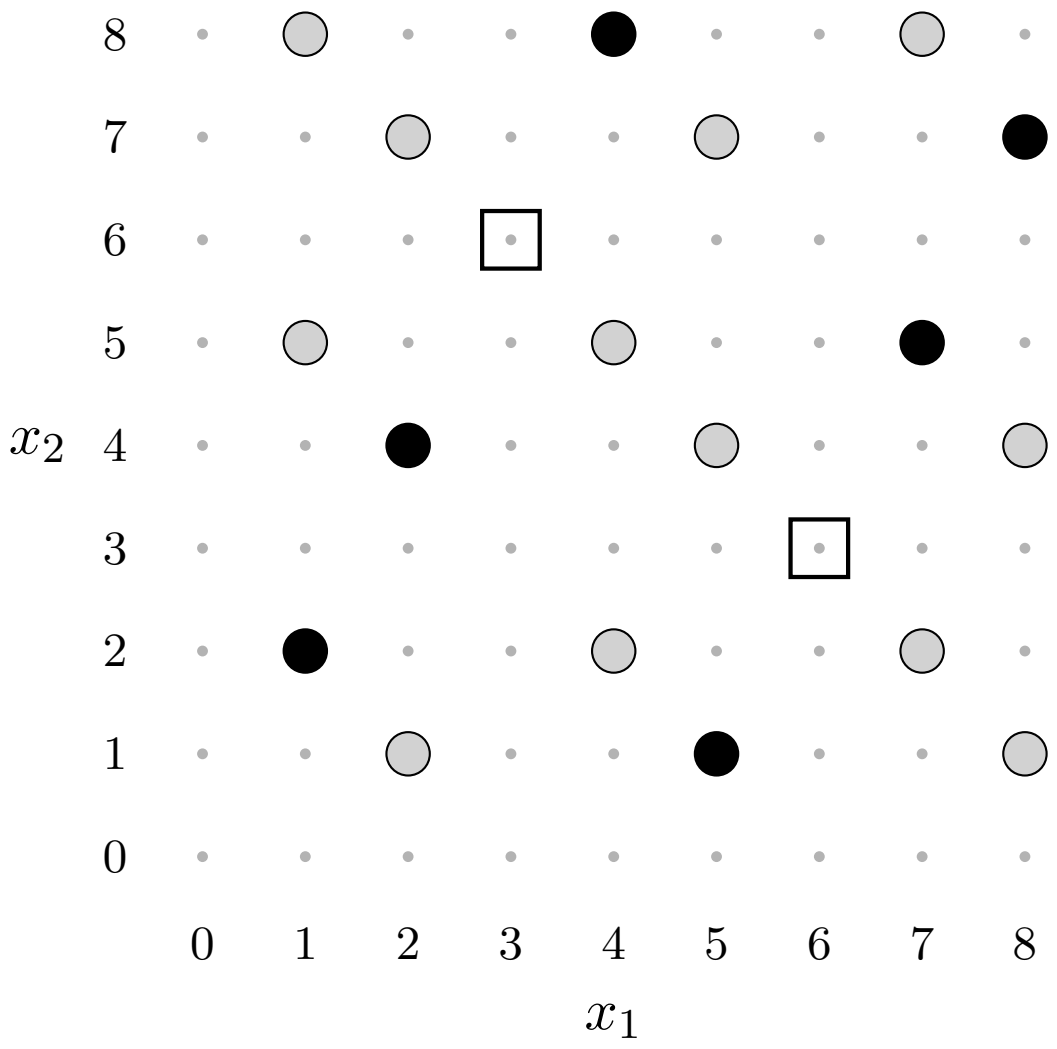

Next we express $\Lambda_{E,M}(z)$ through the intersection of $E$ with a lifted line. Let $\mathcal O_M(z)=\{az:a\in\mathbb Z_M^*\}$ be the orbit of $z\in\mathbb Z_M^d$ under the unit group, and, since $N$ is fixed throughout, let
\begin{equation}\label{eq:lifted-line-definition}
l_{M,z}=\{x\in\mathbb Z_N^d:x\equiv u\pmod M\text{ for some }u\in\mathcal O_M(z)\}
\end{equation}
be the full inverse image of this orbit in $\mathbb Z_N^d$, so that
\begin{equation}\label{eq:lifted-line-mass}
|E\cap l_{M,z}|=\sum_{u\in\mathcal O_M(z)}E_M(u).
\end{equation}
For $z=(z_1,\ldots,z_d)\in\mathbb Z_M^d$ we put $h_M(z)=\gcd(M,z_1,\ldots,z_d)$, computed with integer representatives (the result does not depend on their choice), and
\begin{equation}\label{eq:kappa-definition}
\kappa_M(z)=\frac{\varphi(M)}{\varphi\left(\frac{M}{h_M(z)}\right)}.
\end{equation}
Figure \ref{fig:lifted} shows these objects in $\mathbb Z_9^2$.

\begin{proposition}[Lifted unit lines and stabilizers]\label{prop:unit-orbit}
For every divisor $M$ of $N$ and every $z\in\mathbb Z_M^d$, the stabilizer $\operatorname{Stab}_{\mathbb Z_M^*}(z)=\{a\in\mathbb Z_M^*:az=z\}$ satisfies
\begin{equation}\label{eq:stabilizer-size}
|\operatorname{Stab}_{\mathbb Z_M^*}(z)|=\kappa_M(z),
\end{equation}
and
\begin{equation}\label{eq:Lambda-line}
\Lambda_{E,M}(z)=\kappa_M(z)|E\cap l_{M,z}|.
\end{equation}
If $M$ is squarefree, then
\begin{equation}\label{eq:kappa-squarefree}
\kappa_M(z)=\varphi(h_M(z)).
\end{equation}
\end{proposition}

\begin{proof}
Put $h=h_M(z)$ and $m=\frac{M}{h}$, choose integer representatives and write $z_i=hw_i$, so that $\gcd(m,w_1,\ldots,w_d)=1$ by the definition of $h$. A unit $a$ fixes $z$ if and only if $M$ divides $(a-1)z_i$ for every $i$, that is, if and only if $m$ divides $(a-1)w_i$ for every $i$. Since $\gcd(m,w_1,\ldots,w_d)=1$, there are integers $b_1,\ldots,b_d,c$ with
$$b_1w_1+\cdots+b_dw_d+cm=1,$$
and multiplying this relation by $a-1$ shows that the last family of divisibilities is equivalent to $a\equiv1\pmod m$. Thus the stabilizer of $z$ is the kernel of the reduction homomorphism from $\mathbb Z_M^*$ to $\mathbb Z_m^*$. This homomorphism is surjective, because for each prime power dividing $M$ a unit modulo the corresponding prime-power divisor of $m$ lifts to a unit modulo the full prime power, and the local lifts can be combined by the Chinese remainder theorem. Its kernel therefore has $\frac{\varphi(M)}{\varphi(m)}=\kappa_M(z)$ elements, which proves \eqref{eq:stabilizer-size}.

As $a$ ranges over $\mathbb Z_M^*$, every element of $\mathcal O_M(z)$ is consequently attained exactly $\kappa_M(z)$ times, so that
$$\Lambda_{E,M}(z)=\kappa_M(z)\sum_{u\in\mathcal O_M(z)}E_M(u),$$
and the identity \eqref{eq:Lambda-line} follows from \eqref{eq:lifted-line-mass}. Finally, if $M$ is squarefree, then $h$ and $\frac{M}{h}$ are relatively prime, so that $\varphi(M)=\varphi(h)\varphi(\frac{M}{h})$, which is \eqref{eq:kappa-squarefree}.
\end{proof}

\begin{corollary}[Divisor-line $L^2$ estimate]\label{cor:line-L2}
Let $N\geq2$ and let $E\subset\mathbb Z_N^d$. Then
\begin{equation}\label{eq:line-L2}
\begin{aligned}
\sum_{t\in\mathbb Z_N}\nu(t)^2\leq{}&\frac{|E|^4}{N}\\
&+|E|N^{2d-1}\sum_{\substack{M\mid N\\M>1}}\sum_{z\in\mathbb Z_M^d}\kappa_M(z)|E\cap l_{M,z}|\left|\widehat{1_E}\left(\frac{N}{M}z\right)\right|^2.
\end{aligned}
\end{equation}
\end{corollary}

\begin{proof}
It suffices to substitute \eqref{eq:Lambda-line} into \eqref{eq:divisor-L2}.
\end{proof}

\begin{remark}[Squarefree and prime-power stabilizers]\label{rem:stabilizer-specializations}
If $N$ is squarefree, every divisor $M$ is squarefree and the coefficient in \eqref{eq:line-L2} is $\varphi(h_M(z))$, which is the formula one obtains by splitting the nonzero scalar variable into squarefree divisor strata. Suppose now that $M=p^j$ and $h_M(z)=p^r$. If $0\leq r<j$, then
$$\kappa_{p^j}(z)=\frac{\varphi(p^j)}{\varphi(p^{j-r})}=p^r,$$
while for $z=0$ we have $r=j$ and $\kappa_{p^j}(0)=\varphi(p^j)$. Thus over a prime power the formula involves nested thickened lines, each carrying its exact $p$-adic stabilizer, as in Figure \ref{fig:lifted}.
\end{remark}

The zero frequency can be displayed separately.

\begin{corollary}\label{cor:separated-zero}
Under the assumptions of Corollary \ref{cor:line-L2},
\begin{equation}\label{eq:separated-zero}
\begin{aligned}
\sum_{t\in\mathbb Z_N}\nu(t)^2\leq{}&\frac{|E|^4}{N}+|E|N^{2d-1}\sum_{\substack{M\mid N\\M>1}}\sum_{\substack{z\in\mathbb Z_M^d\\z\neq0}}\kappa_M(z)|E\cap l_{M,z}|\left|\widehat{1_E}\left(\frac{N}{M}z\right)\right|^2\\
&+\frac{|E|^3}{N}\sum_{\substack{M\mid N\\M>1}}\varphi(M)|E\cap(M\mathbb Z_N)^d|.
\end{aligned}
\end{equation}
\end{corollary}

\begin{proof}
For $z=0$ we have $h_M(0)=M$, $\kappa_M(0)=\varphi(M)$ and $l_{M,0}=(M\mathbb Z_N)^d$, and moreover $|\widehat{1_E}(0)|^2=|E|^2N^{-2d}$. Substituting these values into the part of \eqref{eq:line-L2} with $z=0$ produces the last line of \eqref{eq:separated-zero}.
\end{proof}

\begin{remark}\label{rem:primitive-points}
Over a field, removing the origin from $E$ eliminates the exceptional zero-frequency term, but over $\mathbb Z_N$ this is not enough. A nonzero vector may lie in $(M\mathbb Z_N)^d$ for some divisor $M$ with $1<M<N$, in which case it is annihilated by the nonzero scalar $\frac{N}{M}$. The last line of \eqref{eq:separated-zero} vanishes if every $x=(x_1,\ldots,x_d)\in E$ is primitive, in the sense that $\gcd(x_1,\ldots,x_d,N)=1$.
\end{remark}

\section{Erd\H{o}s-type lower bounds}
\label{section:Erdos}

The divisor-line formula leads to a lower bound that keeps the geometry of $E$ at every quotient scale. For $M\mid N$ let
\begin{equation}\label{eq:line-concentration}
L_E(M)=\max_{z\in\mathbb Z_M^d}\kappa_M(z)|E\cap l_{M,z}|
\end{equation}
be the largest stabilizer-weighted intersection of $E$ with a lifted line at modulus $M$.

\begin{theorem}[Line-sensitive second moment and dot-product bound]\label{thm:line-sensitive}
Let $N\geq2$ and let $\emptyset\neq E\subset\mathbb Z_N^d$. Then
\begin{equation}\label{eq:line-sensitive-second-moment}
\sum_{t\in\mathbb Z_N}\nu(t)^2\leq\frac{|E|^4}{N}+\frac{|E|}{N}\sum_{\substack{M\mid N\\M>1}}M^dC_E(M)L_E(M).
\end{equation}
Consequently,
\begin{equation}\label{eq:line-sensitive-Pi}
|\Pi(E)|\geq\frac{N}{1+\frac{1}{|E|^3}\displaystyle\sum_{\substack{M\mid N\\M>1}}M^dC_E(M)L_E(M)}.
\end{equation}
\end{theorem}

\begin{proof}
By Corollary \ref{cor:line-L2} and the definition of $L_E(M)$,
$$\sum_{t\in\mathbb Z_N}\nu(t)^2\leq\frac{|E|^4}{N}+|E|N^{2d-1}\sum_{\substack{M\mid N\\M>1}}L_E(M)\sum_{z\in\mathbb Z_M^d}\left|\widehat{1_E}\left(\frac{N}{M}z\right)\right|^2,$$
and the restricted Parseval identity \eqref{eq:restricted-Parseval} evaluates the inner sum as $\frac{M^d}{N^{2d}}C_E(M)$, which proves \eqref{eq:line-sensitive-second-moment}. Since $\sum_t\nu(t)=|E|^2$ and $\nu$ vanishes outside $\Pi(E)$, the Cauchy--Schwarz inequality shows that
$$|E|^4\leq|\Pi(E)|\sum_{t\in\mathbb Z_N}\nu(t)^2,$$
and combining this inequality with \eqref{eq:line-sensitive-second-moment} we arrive at \eqref{eq:line-sensitive-Pi}.
\end{proof}

\begin{corollary}[A radial-concentration criterion]\label{cor:radial-concentration}
For a nonempty set $E\subset\mathbb Z_N^d$ put
$$\mathcal L_N(E)=\sum_{\substack{M\mid N\\M>1}}L_E(M).$$
Then
\begin{equation}\label{eq:radial-concentration-Pi}
|\Pi(E)|\geq\frac{N}{1+\frac{N^d\mathcal L_N(E)}{|E|^2}}.
\end{equation}
In particular, $|\Pi(E)|\geq\frac{N}{2}$ whenever $|E|\geq N^{\frac{d}{2}}\sqrt{\mathcal L_N(E)}$.
\end{corollary}

\begin{proof}
By \eqref{eq:congruence-energy-crude},
$$M^dC_E(M)\leq M^d\left(\frac{N}{M}\right)^d|E|=N^d|E|,$$
and substituting this bound into \eqref{eq:line-sensitive-Pi} proves \eqref{eq:radial-concentration-Pi}. The last assertion holds because the second term in the denominator is then at most one.
\end{proof}

We now discard the line information and obtain a bound that depends only on $|E|$ and on the arithmetic of $N$, through the divisor sum
$$\beta_d(N)=\sum_{\substack{M\mid N\\M>1}}\frac{\varphi(M)}{M^d}$$
defined in the introduction.

\begin{proof}[Proof of Theorem \ref{thm:cardinality-lower}]
Let $M\mid N$ and $D=\frac{N}{M}$. By \eqref{eq:Lambda-definition} and \eqref{eq:reduction-basic},
$$\Lambda_{E,M}(z)=\sum_{a\in\mathbb Z_M^*}E_M(az)\leq\varphi(M)D^d$$
for every $z\in\mathbb Z_M^d$, and by Proposition \ref{prop:unit-orbit} this is the statement that
\begin{equation}\label{eq:L-crude}
L_E(M)\leq\varphi(M)\left(\frac{N}{M}\right)^d.
\end{equation}
Summing over $M$, we find
$$\mathcal L_N(E)\leq N^d\sum_{\substack{M\mid N\\M>1}}\frac{\varphi(M)}{M^d}=N^d\beta_d(N).$$
The proof of Corollary \ref{cor:radial-concentration} shows that \eqref{eq:line-sensitive-second-moment} implies $\sum_t\nu(t)^2\leq\frac{|E|^4}{N}+|E|^2N^{d-1}\mathcal L_N(E)$, and inserting the bound for $\mathcal L_N(E)$ proves \eqref{eq:second-moment-cardinality}. Inserting the same bound into \eqref{eq:radial-concentration-Pi} proves \eqref{eq:Pi-lower-main}.
\end{proof}

\begin{corollary}[Positive-proportion theorem]\label{cor:positive-proportion}
Let $C>0$. If
\begin{equation}\label{eq:C-threshold}
|E|\geq CN^d\sqrt{\beta_d(N)},
\end{equation}
then
\begin{equation}\label{eq:C-proportion}
|\Pi(E)|\geq\frac{C^2}{C^2+1}N.
\end{equation}
In particular, $|\Pi(E)|\geq\frac{N}{2}$ whenever
\begin{equation}\label{eq:half-threshold}
|E|\geq N^d\sqrt{\beta_d(N)}.
\end{equation}
\end{corollary}

\begin{proof}
The hypothesis \eqref{eq:C-threshold} says that $\frac{N^{2d}\beta_d(N)}{|E|^2}\leq\frac{1}{C^2}$, and \eqref{eq:C-proportion} follows from \eqref{eq:Pi-lower-main}.
\end{proof}

The arithmetic factor becomes multiplicative once the term $1$ is restored.

\begin{proposition}\label{prop:beta-Euler}
For every $N\geq2$,
\begin{equation}\label{eq:beta-divisor-sum}
1+\beta_d(N)=\sum_{M\mid N}\frac{\varphi(M)}{M^d}=\prod_{p^a\Vert N}\left(1+\sum_{j=1}^a\frac{\varphi(p^j)}{p^{jd}}\right).
\end{equation}
If $N$ is squarefree, then
\begin{equation}\label{eq:beta-squarefree-product}
1+\beta_d(N)=\prod_{p\mid N}\left(1+\frac{p-1}{p^d}\right).
\end{equation}
\end{proposition}

\begin{proof}
The function $M\mapsto\frac{\varphi(M)}{M^d}$ is multiplicative, and the first identity is the Euler product of its divisor sum. If $N$ is squarefree, only the exponents $0$ and $1$ occur, and \eqref{eq:beta-squarefree-product} follows.
\end{proof}

In the next statement $\zeta$ denotes the Riemann zeta function.

\begin{proposition}[Nonvacuity in dimensions at least three]\label{prop:nonvacuity}
If $d\geq3$, then for every positive integer $N$,
\begin{equation}\label{eq:zeta-upper}
1+\beta_d(N)<\frac{\zeta(d-1)}{\zeta(d)}<2.
\end{equation}
In particular,
\begin{equation}\label{eq:beta-less-one}
\beta_d(N)<1
\end{equation}
for $d\geq3$, and the threshold in \eqref{eq:half-threshold} is strictly smaller than $N^d$.
\end{proposition}

\begin{proof}
For a fixed prime $p$,
$$1+\sum_{j=1}^{\infty}\frac{\varphi(p^j)}{p^{jd}}=1+\left(1-\frac{1}{p}\right)\sum_{j=1}^{\infty}p^{-j(d-1)}=\frac{1-p^{-d}}{1-p^{-(d-1)}},$$
and every finite local factor in \eqref{eq:beta-divisor-sum} is strictly smaller than the corresponding infinite factor, the finite factor being $1$ at the primes that do not divide $N$. Therefore
$$1+\beta_d(N)<\prod_p\frac{1-p^{-d}}{1-p^{-(d-1)}}=\frac{\zeta(d-1)}{\zeta(d)}.$$
Since $d\geq3$, we have $\zeta(d-1)\leq\zeta(2)<2$ and $\zeta(d)>1$, which proves \eqref{eq:zeta-upper} and \eqref{eq:beta-less-one}.
\end{proof}

\begin{remark}[The planar case]\label{rem:planar-vacuity}
In dimension $d=2$ the quantity $\beta_2(N)$ is not bounded uniformly in $N$. If $N$ is the product of the primes up to a parameter $X$, then
$$1+\beta_2(N)=\prod_{p\leq X}\left(1+\frac{p-1}{p^2}\right),$$
and the logarithm of this product is comparable to $\sum_{p\leq X}\frac{1}{p}$, which tends to infinity by the classical divergence of the sum of the reciprocals of the primes \cite{Apostol76}. Thus the sufficient condition \eqref{eq:half-threshold} can exceed the ambient cardinality $N^2$. This does not contradict Theorem \ref{thm:cardinality-lower}. It shows only that the worst-case congruence and lifted-line estimates used in its proof are not adequate for highly composite planar moduli.
\end{remark}

Recall that $p_0(N)$ is the least prime divisor of $N$ and $\tau(N)$ is the number of its positive divisors.

\begin{corollary}[A least-prime-divisor form]\label{cor:least-prime-general}
For every $N\geq2$,
\begin{equation}\label{eq:beta-tau-bound}
\beta_d(N)\leq\frac{\tau(N)-1}{p_0(N)^{d-1}}.
\end{equation}
Consequently, $|\Pi(E)|\geq\frac{N}{2}$ whenever
\begin{equation}\label{eq:tau-threshold}
|E|\geq\sqrt{\tau(N)-1}\frac{N^d}{p_0(N)^{\frac{d-1}{2}}}.
\end{equation}
\end{corollary}

\begin{proof}
For every divisor $M>1$ of $N$,
$$\frac{\varphi(M)}{M^d}\leq\frac{1}{M^{d-1}}\leq\frac{1}{p_0(N)^{d-1}},$$
and there are $\tau(N)-1$ such divisors. This proves \eqref{eq:beta-tau-bound}, and the statement about \eqref{eq:tau-threshold} follows from Corollary \ref{cor:positive-proportion}.
\end{proof}

\begin{remark}[Comparison with Vinh and Nguyen Van The--Vinh]\label{rem:comparison-ring-literature}
Vinh \cite{Vinh15} proved that, for sufficiently large odd $N$, every unit of $\mathbb Z_N$ is a dot product of two points of $E$ whenever
$$|E|\geq\sqrt{2}\tau(N)\frac{N^d}{p_0(N)^{\frac{d-1}{2}}}.$$
This conclusion specifies which residues occur, and Corollary \ref{cor:unit-covering-general} below reaches every unit with $\sqrt{2}\tau(N)$ replaced by $\tau(N)-1$, for every $N\geq2$. The average pinned estimate that we derive next answers a different question, since it counts the values seen from a point of $E$ and averages over the choice of that point.

We now describe the precise overlap with the argument of Nguyen Van The and Vinh for ordinary dot products, which is the case $k=1$ in their notation. For $y\in E$ let $\mu_y(t)$ be the number of $x\in E$ with $x\cdot y=t$, let $\Pi_y(E)=\{x\cdot y:x\in E\}$, and put
$$K_1(E)=\sum_{y\in E}\sum_{t\in\mathbb Z_N}\mu_y(t)^2.$$
The case $k=1$ of their second-moment estimate \cite[Lemma 5.2]{TheVinh22} reads
\begin{equation}\label{eq:TheVinh-k1-second-moment}
K_1(E)\ll\frac{|E|^3}{N}+\frac{\tau(N)N^{2d-1}}{p_0(N)^{d-1}}|E|,
\end{equation}
and their Cauchy--Schwarz argument then shows that
\begin{equation}\label{eq:TheVinh-k1-positive-density}
\frac{1}{|E|}\sum_{y\in E}|\Pi_y(E)|\gg N\text{ whenever }|E|\gg\sqrt{\tau(N)}\frac{N^d}{p_0(N)^{\frac{d-1}{2}}},
\end{equation}
and hence $|\Pi(E)|\gg N$. This is the specialization of \cite[Theorem 5.1]{TheVinh22} to ordinary dot products.

The character calculation in the proof of Theorem \ref{thm:radial-L2} yields the exact identity
$$K_1(E)=\frac{|E|^3}{N}+N^{2d-1}\sum_{m\in\mathbb Z_N^d}\rho_E(m)|\widehat{1_E}(m)|^2.$$
Indeed, the scalar $s=0$ contributes $\frac{|E|^3}{N}$, and grouping the remaining pairs $(s,y)$ according to the frequency $m=sy$ produces the second term. The divisor decomposition and the estimates in the proof of Theorem \ref{thm:cardinality-lower} then show that
$$K_1(E)\leq\frac{|E|^3}{N}+|E|N^{2d-1}\beta_d(N).$$
Since the Cauchy--Schwarz inequality implies
$$|E|^4=\left(\sum_{y\in E}\sum_{t\in\mathbb Z_N}\mu_y(t)\right)^2\leq\left(\sum_{y\in E}|\Pi_y(E)|\right)K_1(E),$$
we obtain the explicit pinned estimate
\begin{equation}\label{eq:pinned-average-beta}
\frac{1}{|E|}\sum_{y\in E}|\Pi_y(E)|\geq\frac{N}{1+\frac{N^{2d}\beta_d(N)}{|E|^2}}.
\end{equation}
Thus the divisor decomposition implies and sharpens \eqref{eq:TheVinh-k1-second-moment} and \eqref{eq:TheVinh-k1-positive-density}. By \eqref{eq:beta-tau-bound}, the average in \eqref{eq:pinned-average-beta} is at least $\frac{N}{2}$ as soon as $|E|\geq\sqrt{\tau(N)-1}\frac{N^d}{p_0(N)^{\frac{d-1}{2}}}$. Moreover, the estimate applies to even moduli and keeps the radial and congruence information that the least-prime-divisor bound discards.

Nguyen Van The and Vinh also prove a second theorem on dot products, whose proof is pointwise in the target. For sufficiently large odd $N$ and $d>2$ they show \cite[Theorem 2.3]{TheVinh22} that $\Pi(E)=\mathbb Z_N$ whenever
\begin{equation}\label{eq:TheVinh-whole-ring-general}
|E|>\tau(N)\frac{N^d}{p_0(N)^{\frac{d-2}{2}}}.
\end{equation}
Their proof writes $\nu(t)=\frac{|E|^2}{N}+R(t)$ and establishes the uniform estimate
$$|R(t)|\leq\tau(N)\frac{N^{d-1}}{p_0(N)^{\frac{d-2}{2}}}|E|$$
for every $t\in\mathbb Z_N$, and the main term exceeds this error under \eqref{eq:TheVinh-whole-ring-general}. In Section \ref{section:pointwise} we return to a fixed target and prove that $|R(t)|\leq|E|N^{d-1}\gamma_d(N)$ for every modulus, and Proposition \ref{prop:all-dim-sharpness} provides a matching power of the least prime divisor over odd prime powers in every dimension $d\geq3$.
\end{remark}

For squarefree moduli the number of prime divisors leads to a more precise estimate. We write $\omega(N)$ for the number of distinct prime divisors of $N$.

\begin{corollary}[Squarefree moduli with large prime factors]\label{cor:squarefree-large-primes}
Suppose that $N$ is squarefree, let $p_0=p_0(N)$, and let $r=\omega(N)$. Then
\begin{equation}\label{eq:beta-exponential}
\beta_d(N)\leq\exp\left(\frac{r}{p_0^{d-1}}\right)-1.
\end{equation}
If $\frac{r}{p_0^{d-1}}\leq1$, then
\begin{equation}\label{eq:beta-linear}
\beta_d(N)\leq\frac{2r}{p_0^{d-1}},
\end{equation}
and consequently $|\Pi(E)|\geq\frac{N}{2}$ whenever $|E|\geq\sqrt{2r}\frac{N^d}{p_0^{\frac{d-1}{2}}}$.
\end{corollary}

\begin{proof}
By \eqref{eq:beta-squarefree-product} and the inequality $1+x\leq e^x$,
$$1+\beta_d(N)=\prod_{p\mid N}\left(1+\frac{p-1}{p^d}\right)\leq\prod_{p\mid N}\exp\left(\frac{1}{p^{d-1}}\right)\leq\exp\left(\frac{r}{p_0^{d-1}}\right),$$
which proves \eqref{eq:beta-exponential}. The convex function $e^x-1$ vanishes at $x=0$ and is smaller than $2$ at $x=1$, so $e^x-1\leq2x$ for $0\leq x\leq1$, and applying this with $x=\frac{r}{p_0^{d-1}}$ proves \eqref{eq:beta-linear}. The final assertion follows from Corollary \ref{cor:positive-proportion}.
\end{proof}

\begin{corollary}[Power-saving exponents]\label{cor:power-saving}
Suppose that $d\geq2$, that $N$ is squarefree, and that $p_0(N)\geq N^\theta$ for some fixed $\theta>0$. Then, for all sufficiently large $N$, $|\Pi(E)|\geq\frac{N}{2}$ whenever
\begin{equation}\label{eq:theta-threshold}
|E|\geq\sqrt{\frac{2}{\theta}}N^{d-\frac{\theta(d-1)}{2}}.
\end{equation}
If $N$ is a product of a fixed number $r$ of distinct primes, each comparable to $N^{\frac{1}{r}}$, the corresponding exponent is $d-\frac{d-1}{2r}$.
\end{corollary}

\begin{proof}
Since $N$ is divisible by $r=\omega(N)$ distinct primes, each at least $N^\theta$, we have $N\geq N^{\theta r}$, and hence $r\leq\frac{1}{\theta}$. For sufficiently large $N$ this implies
$$\frac{r}{p_0(N)^{d-1}}\leq\frac{1}{\theta}N^{-\theta(d-1)}\leq1,$$
and Corollary \ref{cor:squarefree-large-primes} shows that $\beta_d(N)\leq\frac{2}{\theta}N^{-\theta(d-1)}$. Substituting this bound into the threshold \eqref{eq:half-threshold} proves the statement about \eqref{eq:theta-threshold}. For the last assertion we use $p_0(N)\geq cN^{\frac{1}{r}}$ in \eqref{eq:beta-linear}, which, with $r$ fixed, leads to $\beta_d(N)\leq2rc^{-(d-1)}N^{-\frac{d-1}{r}}$ for all sufficiently large $N$.
\end{proof}

\section{Pointwise estimates and Ramanujan sums}
\label{section:pointwise}

The estimates of Sections \ref{section:incidence} and \ref{section:Erdos} average over the target. What survives when $t$ is fixed? Orthogonality in the point variable leaves the pairs of points whose reductions differ by a unit factor, and each such pair is weighted by a Ramanujan sum whose sign at a prime-power divisor depends on whether the prime divides $t$.

\subsection{Divisor strata of the incidence function}

For $M\mid N$ with $M>1$ we put $D=\frac{N}{M}$ and define, for $t\in\mathbb Z_N$,
$$\mu_M(t)=\frac{1}{N}\sum_{a\in\mathbb Z_M^*}\sum_{x,y\in E}e_M(a(x\cdot y-t)).$$
The expression $e_M(an)$ with $n\in\mathbb Z_N$ is well defined because $M\mid N$.

\begin{lemma}[Divisor strata]\label{lem:stratum-decomposition}
For every $t\in\mathbb Z_N$,
\begin{equation}\label{eq:stratum-decomposition}
\nu(t)=\frac{|E|^2}{N}+\sum_{\substack{M\mid N\\M>1}}\mu_M(t).
\end{equation}
\end{lemma}

\begin{proof}
By \eqref{eq:orthogonality},
$$\nu(t)=\frac{1}{N}\sum_{s\in\mathbb Z_N}\sum_{x,y\in E}e_N(s(x\cdot y-t)),$$
and the term $s=0$ equals $\frac{|E|^2}{N}$. As in the proof of Theorem \ref{thm:divisor-L2}, the nonzero residues $s$ with $\gcd(s,N)=D$ are the products $Da$ with $a\in\mathbb Z_M^*$, and $e_N(Dan)=e_M(an)$ for every $n\in\mathbb Z_N$. Grouping the nonzero scalars according to $D$, or equivalently according to $M=\frac{N}{D}>1$, proves \eqref{eq:stratum-decomposition}.
\end{proof}

We shall need the Ramanujan sums
$$c_M(n)=\sum_{a\in\mathbb Z_M^*}e_M(an),$$
defined for $n\in\mathbb Z_M$. They are real and even in $n$, and they satisfy $c_M(0)=\varphi(M)$ and $|c_M(n)|\leq\varphi(M)$. Let $\mu$ denote the M\"obius function, so that $\mu(m)=(-1)^k$ if $m$ is the product of $k$ distinct primes and $\mu(m)=0$ if $m$ is divisible by the square of a prime. H\"older's formula \cite[Chapter 8]{Apostol76} states that, with $g=\gcd(n,M)$,
\begin{equation}\label{eq:Holder}
c_M(n)=\mu\left(\frac{M}{g}\right)\frac{\varphi(M)}{\varphi\left(\frac{M}{g}\right)}.
\end{equation}
The factor $\frac{\varphi(M)}{\varphi(\frac{M}{g})}$ in \eqref{eq:Holder} is the stabilizer size \eqref{eq:kappa-definition} of any vector $z\in\mathbb Z_M^d$ with $h_M(z)=g$. For a prime power, \eqref{eq:Holder} reads
\begin{equation}\label{eq:Ramanujan-prime-power}
c_{p^j}(n)=\begin{cases}\varphi(p^j),&p^j\mid n,\\-p^{j-1},&p^{j-1}\mid n\text{ and }p^j\nmid n,\\0,&p^{j-1}\nmid n.\end{cases}
\end{equation}

\begin{definition}[Radial energy]\label{def:radial-energy}
For $M\mid N$ and $b\in\mathbb Z_M^*$ let
\begin{equation}\label{eq:radial-energy}
\Theta_{E,M}(b)=|\{(y,y')\in E\times E:y\equiv by'\pmod M\}|=\sum_{u\in\mathbb Z_M^d}E_M(bu)E_M(u).
\end{equation}
\end{definition}

The radial energy is the pointwise counterpart of the radial representation function. It satisfies $\Theta_{E,M}(1)=C_E(M)$ and $\Theta_{E,M}(b)=\Theta_{E,M}(b^{-1})$, and the Cauchy--Schwarz inequality applied to the sum in \eqref{eq:radial-energy}, together with the fact that $u\mapsto bu$ permutes $\mathbb Z_M^d$, shows that
\begin{equation}\label{eq:radial-energy-properties}
0\leq\Theta_{E,M}(b)\leq C_E(M).
\end{equation}
Moreover, by \eqref{eq:Lambda-definition}, Proposition \ref{prop:unit-orbit} and \eqref{eq:reduction-basic},
\begin{equation}\label{eq:radial-energy-sum}
\begin{aligned}
\sum_{b\in\mathbb Z_M^*}\Theta_{E,M}(b)&=\sum_{u\in\mathbb Z_M^d}E_M(u)\Lambda_{E,M}(u)\\
&=\sum_{u\in\mathbb Z_M^d}E_M(u)\kappa_M(u)|E\cap l_{M,u}|\leq|E|L_E(M),
\end{aligned}
\end{equation}
so $\sum_b\Theta_{E,M}(b)$ counts the pairs of points of $E$ that lie on a common lifted unit line modulo $M$, each pair weighted by the stabilizer of the line.

\begin{lemma}[Pointwise second-moment identity]\label{lem:pointwise-second-moment}
For $x\in\mathbb Z_N^d$ put
$$\mu_{M,x}(t)=\frac{1}{N}\sum_{a\in\mathbb Z_M^*}\sum_{y\in E}e_M(a(x\cdot y-t)).$$
Then, for every $t\in\mathbb Z_N$,
\begin{equation}\label{eq:pointwise-second-moment}
\sum_{x\in\mathbb Z_N^d}|\mu_{M,x}(t)|^2=N^{d-2}\sum_{b\in\mathbb Z_M^*}c_M(t(b-1))\Theta_{E,M}(b).
\end{equation}
\end{lemma}

\begin{proof}
Expanding the square, we find
$$|\mu_{M,x}(t)|^2=\frac{1}{N^2}\sum_{a,a'\in\mathbb Z_M^*}e_M(t(a'-a))\sum_{y,y'\in E}e_M(x\cdot(ay-a'y')).$$
For $w\in\mathbb Z_N^d$ the quantity $e_M(x\cdot w)$ depends only on the reductions $\bar x$ and $\bar w$ of $x$ and $w$ modulo $M$, and each residue class modulo $M$ contains $D^d$ elements of $\mathbb Z_N^d$, so that
$$\sum_{x\in\mathbb Z_N^d}e_M(x\cdot w)=D^d\sum_{\bar x\in\mathbb Z_M^d}e_M(\bar x\cdot\bar w)=N^d1_{\{w\equiv0\pmod M\}}.$$
Applying this with $w=ay-a'y'$, we see that $\sum_x|\mu_{M,x}(t)|^2$ equals
$$N^{d-2}\sum_{a,a'\in\mathbb Z_M^*}e_M(t(a'-a))|\{(y,y')\in E\times E:ay\equiv a'y'\pmod M\}|.$$
We now write $a'=ab$ with $b\in\mathbb Z_M^*$. Since $a$ is a unit modulo $M$, the condition $ay\equiv aby'$ is equivalent to $y\equiv by'\pmod M$, the phase becomes $e_M(ta(b-1))$, and summing over $a$ first produces $c_M(t(b-1))$. This proves \eqref{eq:pointwise-second-moment}.
\end{proof}

\begin{theorem}[Pointwise Ramanujan-sum estimate]\label{thm:pointwise-Ramanujan}
Let $N\geq2$, let $E\subset\mathbb Z_N^d$, and let $t\in\mathbb Z_N$. For every divisor $M>1$ of $N$,
\begin{equation}\label{eq:pointwise-Ramanujan-level}
|\mu_M(t)|^2\leq|E|N^{d-2}\sum_{b\in\mathbb Z_M^*}c_M(t(b-1))\Theta_{E,M}(b).
\end{equation}
Consequently,
\begin{equation}\label{eq:pointwise-Ramanujan}
\left|\nu(t)-\frac{|E|^2}{N}\right|\leq|E|^{\frac{1}{2}}N^{\frac{d-2}{2}}\sum_{\substack{M\mid N\\M>1}}\left(\sum_{b\in\mathbb Z_M^*}c_M(t(b-1))\Theta_{E,M}(b)\right)^{\frac{1}{2}}.
\end{equation}
\end{theorem}

\begin{proof}
Since $\mu_M(t)=\sum_{x\in E}\mu_{M,x}(t)$, the Cauchy--Schwarz inequality in $x$ yields
$$|\mu_M(t)|^2\leq|E|\sum_{x\in E}|\mu_{M,x}(t)|^2\leq|E|\sum_{x\in\mathbb Z_N^d}|\mu_{M,x}(t)|^2,$$
and Lemma \ref{lem:pointwise-second-moment} proves \eqref{eq:pointwise-Ramanujan-level}. In particular, the right-hand side of \eqref{eq:pointwise-Ramanujan-level} is a nonnegative real number. The estimate \eqref{eq:pointwise-Ramanujan} follows from Lemma \ref{lem:stratum-decomposition} and the triangle inequality.
\end{proof}

\begin{remark}[Orthogonality in $t$ and orthogonality in $x$]\label{rem:orthogonality-t-x}
The proof of Theorem \ref{thm:radial-L2} applies the Cauchy--Schwarz inequality in $x$ over $E$ and then sums over $t$. Orthogonality in $t$ produces the condition $x\cdot(y-y')=0$ while $x$ stays in $E$, and the outcome is the radial representation function with Fourier weights. Here $t$ is fixed, so we extend $x$ to all of $\mathbb Z_N^d$ and use orthogonality in $x$ instead. The condition becomes $ay\equiv a'y'\pmod M$, the phase $e_M(t(a'-a))$ survives, and after the substitution $a'=ab$ the sum over $a$ is a Ramanujan sum. The right-hand side of \eqref{eq:pointwise-Ramanujan-level} is what remains of the radial term at a fixed target, namely the pairs of points of $E$ on a common lifted unit line, weighted by $c_M$. The proof of \cite[Theorem 2.3]{TheVinh22} follows the same steps, with $|c_M(t(b-1))|$ replaced by $\varphi(M)$ and the radial energy by its largest possible value. Within each level the identity of Lemma \ref{lem:pointwise-second-moment} is exact, so the only losses come from the Cauchy--Schwarz inequality, from the extension of $x$ from $E$ to $\mathbb Z_N^d$, and from the triangle inequality across levels.
\end{remark}

\subsection{Line-sensitive and cardinality-only whole-ring estimates}

\begin{corollary}[Line-sensitive pointwise estimate]\label{cor:pointwise-line}
For every $t\in\mathbb Z_N$,
\begin{equation}\label{eq:pointwise-line}
\left|\nu(t)-\frac{|E|^2}{N}\right|\leq|E|N^{\frac{d-2}{2}}\sum_{\substack{M\mid N\\M>1}}\sqrt{\varphi(M)L_E(M)}.
\end{equation}
Consequently, $\Pi(E)=\mathbb Z_N$ whenever
\begin{equation}\label{eq:pointwise-line-covering}
|E|>N^{\frac{d}{2}}\sum_{\substack{M\mid N\\M>1}}\sqrt{\varphi(M)L_E(M)}.
\end{equation}
\end{corollary}

\begin{proof}
Since $|c_M|\leq\varphi(M)$ and $\Theta_{E,M}\geq0$, the bound \eqref{eq:radial-energy-sum} shows that
$$\sum_{b\in\mathbb Z_M^*}c_M(t(b-1))\Theta_{E,M}(b)\leq\varphi(M)|E|L_E(M),$$
and substituting this into \eqref{eq:pointwise-Ramanujan} proves \eqref{eq:pointwise-line}. Under \eqref{eq:pointwise-line-covering} the right-hand side of \eqref{eq:pointwise-line} is smaller than $\frac{|E|^2}{N}$, so $\nu(t)>0$ for every $t$.
\end{proof}

Corollary \ref{cor:pointwise-line} should be compared with Corollary \ref{cor:radial-concentration}. At a fixed target one pays a factor $\sqrt{\varphi(M)}$ at each level, together with the triangle inequality across levels, but the geometric input is the same quantity $L_E(M)$. Discarding the line information, we obtain a bound that depends only on $|E|$ and the arithmetic of $N$, expressed through the divisor sum
$$\gamma_d(N)=\sum_{\substack{M\mid N\\M>1}}\frac{\varphi(M)}{M^{\frac{d}{2}}}$$
defined in the introduction.

\begin{corollary}[Cardinality-only whole-ring estimate]\label{cor:pointwise-cardinality}
Let $N\geq2$, $d\geq1$ and $E\subset\mathbb Z_N^d$. For every $t\in\mathbb Z_N$,
\begin{equation}\label{eq:pointwise-cardinality}
\left|\nu(t)-\frac{|E|^2}{N}\right|\leq|E|N^{d-1}\gamma_d(N).
\end{equation}
Consequently, $\Pi(E)=\mathbb Z_N$ whenever
\begin{equation}\label{eq:gamma-covering}
|E|>N^d\gamma_d(N).
\end{equation}
\end{corollary}

\begin{proof}
By \eqref{eq:L-crude}, $L_E(M)\leq\varphi(M)(\frac{N}{M})^d$, so that
$$\sqrt{\varphi(M)L_E(M)}\leq\varphi(M)\left(\frac{N}{M}\right)^{\frac{d}{2}},$$
and substituting this bound into \eqref{eq:pointwise-line} proves \eqref{eq:pointwise-cardinality}. The covering statement follows at once.
\end{proof}

\begin{proposition}\label{prop:gamma-Euler}
For every $N\geq2$ and $d\geq2$,
\begin{equation}\label{eq:gamma-Euler}
1+\gamma_d(N)=\prod_{p^a\Vert N}\left(1+\sum_{j=1}^a\frac{\varphi(p^j)}{p^{\frac{jd}{2}}}\right)
\end{equation}
and
\begin{equation}\label{eq:gamma-tau}
\gamma_d(N)\leq\frac{\tau(N)-1}{p_0(N)^{\frac{d-2}{2}}}.
\end{equation}
Moreover, for $q=p^\ell$,
\begin{equation}\label{eq:gamma-prime-power}
\gamma_d(q)=\left(1-\frac{1}{p}\right)\sum_{j=1}^{\ell}p^{-j\frac{d-2}{2}}\leq\frac{1-\frac{1}{p}}{1-p^{-\frac{d-2}{2}}}p^{-\frac{d-2}{2}},
\end{equation}
where the inequality requires $d\geq3$.
\end{proposition}

\begin{proof}
The function $M\mapsto\frac{\varphi(M)}{M^{\frac{d}{2}}}$ is multiplicative, which yields \eqref{eq:gamma-Euler}. For every divisor $M>1$ of $N$,
$$\frac{\varphi(M)}{M^{\frac{d}{2}}}\leq M^{-\frac{d-2}{2}}\leq p_0(N)^{-\frac{d-2}{2}},$$
and there are $\tau(N)-1$ such divisors, which proves \eqref{eq:gamma-tau}. For $q=p^\ell$ the divisors larger than one are the powers $p^j$ with $1\leq j\leq\ell$, and
$$\frac{\varphi(p^j)}{p^{\frac{jd}{2}}}=\left(1-\frac{1}{p}\right)p^{-j\frac{d-2}{2}},$$
so summing the geometric progression proves \eqref{eq:gamma-prime-power}.
\end{proof}

\begin{corollary}[Comparison with the whole-ring theorem of Nguyen Van The and Vinh]\label{cor:whole-ring-comparison}
Let $N\geq2$ and $d\geq3$. Then $\Pi(E)=\mathbb Z_N$ whenever
$$|E|>(\tau(N)-1)\frac{N^d}{p_0(N)^{\frac{d-2}{2}}},$$
and for $q=p^\ell$ we have $\Pi(E)=\mathbb Z_q$ whenever
$$|E|>\frac{1-\frac{1}{p}}{1-p^{-\frac{d-2}{2}}}q^{d-\frac{d-2}{2\ell}}.$$
\end{corollary}

\begin{proof}
It suffices to combine Corollary \ref{cor:pointwise-cardinality} with \eqref{eq:gamma-tau} and \eqref{eq:gamma-prime-power}, and to note that $q^dp^{-\frac{d-2}{2}}=q^{d-\frac{d-2}{2\ell}}$.
\end{proof}

For a prime power the summands in \eqref{eq:gamma-prime-power} form a decreasing geometric progression when $d\geq3$, while in the plane every summand equals $1-\frac{1}{p}$, so that $\gamma_2(p^\ell)=\ell(1-\frac{1}{p})$.

\begin{proposition}[Nonvacuity in dimensions at least five]\label{prop:gamma-nonvacuity}
If $d\geq5$, then for every positive integer $N$,
\begin{equation}\label{eq:gamma-zeta}
1+\gamma_d(N)<\frac{\zeta\left(\frac{d-2}{2}\right)}{\zeta\left(\frac{d}{2}\right)}\leq\frac{\zeta\left(\frac{3}{2}\right)}{\zeta\left(\frac{5}{2}\right)}<2.
\end{equation}
In particular, $\gamma_d(N)<1$ for $d\geq5$, and the threshold in \eqref{eq:gamma-covering} is strictly smaller than $N^d$.
\end{proposition}

\begin{proof}
For a fixed prime $p$ and $s>1$,
$$1+\sum_{j=1}^{\infty}\frac{\varphi(p^j)}{p^{js}}=1+\left(1-\frac{1}{p}\right)\frac{p^{-(s-1)}}{1-p^{-(s-1)}}=\frac{1-p^{-s}}{1-p^{-(s-1)}}.$$
With $s=\frac{d}{2}$, every finite local factor in \eqref{eq:gamma-Euler} is strictly smaller than this infinite factor, and therefore
$$1+\gamma_d(N)<\prod_p\frac{1-p^{-\frac{d}{2}}}{1-p^{-\frac{d-2}{2}}}=\frac{\zeta\left(\frac{d-2}{2}\right)}{\zeta\left(\frac{d}{2}\right)},$$
where the product converges because $\frac{d-2}{2}>1$. Writing $u=p^{-s}$, the local factor equals $\frac{1-u}{1-pu}$, whose derivative in $u$ is $\frac{p-1}{(1-pu)^2}>0$. The factor is therefore increasing in $u\in(0,\frac{1}{p})$, hence decreasing in $s$, and the middle inequality in \eqref{eq:gamma-zeta} holds for every $d\geq5$. Finally, $\zeta(\frac{3}{2})<2.613$ and $\zeta(\frac{5}{2})>1.341$, so the last ratio is smaller than $1.95$.
\end{proof}

For $d=3$ and $d=4$ the product in \eqref{eq:gamma-Euler} is unbounded as $N$ varies. Indeed, if $N$ is the product of the primes up to $X$, the local factor at each such prime is $1+(1-\frac{1}{p})p^{-\frac{d-2}{2}}$, and the sum of the logarithms of these factors diverges as $X$ tends to infinity. On the other hand, if $d\geq3$ and the number of distinct prime factors of $N$ stays bounded while the least of them tends to infinity, then \eqref{eq:gamma-Euler} and the geometric sum in \eqref{eq:gamma-prime-power} show that $\gamma_d(N)$ tends to zero, uniformly in the multiplicities of the primes.

\subsection{Unit targets over prime powers}

Over a prime power, the Ramanujan sums attached to a unit target have a sign.

\begin{lemma}[Nonpositivity off the diagonal]\label{lem:prime-power-sign}
Let $M=p^j$ with $j\geq1$, let $t\in\mathbb Z_{p^j}$ with $p\nmid t$, and let $b\in\mathbb Z_{p^j}^*$ with $b\neq1$. Then
$$c_{p^j}(t(b-1))=\begin{cases}-p^{j-1},&b\equiv1\pmod{p^{j-1}},\\0,&\text{otherwise}.\end{cases}$$
In particular, $c_{p^j}(t(b-1))\leq0$.
\end{lemma}

\begin{proof}
Since $p\nmid t$, the $p$-adic valuation of $t(b-1)$ equals that of $b-1$, which is at most $j-1$ because $b\neq1$ in $\mathbb Z_{p^j}$. The claim now follows from \eqref{eq:Ramanujan-prime-power}.
\end{proof}

\begin{proof}[Proof of Theorem \ref{thm:prime-power-units}]
Fix $1\leq j\leq\ell$ and put $M=p^j$. By Lemma \ref{lem:prime-power-sign} and \eqref{eq:radial-energy-properties}, every term with $b\neq1$ on the right-hand side of \eqref{eq:pointwise-Ramanujan-level} is nonpositive, while the term with $b=1$ equals $\varphi(p^j)C_E(p^j)$. Together with \eqref{eq:congruence-energy-crude} this implies
$$|\mu_{p^j}(t)|^2\leq|E|q^{d-2}\varphi(p^j)C_E(p^j)\leq|E|^2q^{2d-2}\frac{\varphi(p^j)}{p^{jd}},$$
and since $\varphi(p^j)=(1-\frac{1}{p})p^j$,
$$|\mu_{p^j}(t)|\leq|E|q^{d-1}\sqrt{1-\frac{1}{p}}p^{-j\frac{d-1}{2}}.$$
Summing over $j$ and using Lemma \ref{lem:stratum-decomposition} proves \eqref{eq:prime-power-units-error}, and the covering statement under \eqref{eq:prime-power-units-covering} follows. The geometric progression in \eqref{eq:prime-power-units-error} is smaller than $\frac{p^{-\frac{d-1}{2}}}{1-p^{-\frac{d-1}{2}}}$, and $q^dp^{-\frac{d-1}{2}}=q^{d-\frac{d-1}{2\ell}}$, which yields \eqref{eq:prime-power-units-constant}. For $d\geq2$ the constant in \eqref{eq:prime-power-units-constant} is at most
$$\frac{\sqrt{1-\frac{1}{p}}}{1-p^{-\frac{1}{2}}}=\sqrt{\frac{\sqrt{p}+1}{\sqrt{p}-1}},$$
which decreases in $p$ and equals $\sqrt{\frac{\sqrt{3}+1}{\sqrt{3}-1}}<1.94$ at $p=3$.
\end{proof}

For $\ell=1$ the condition \eqref{eq:prime-power-units-covering} reads $|E|>\sqrt{(p-1)p^d}$. For general $\ell$, the sign used by Covert, Iosevich and Pakianathan \cite{CIP12} leaves a geometric progression, which yields another proof of Nica's uniform exponent for odd $p$ and the same exponent for $p=2$. The constant smaller than $2$ in \eqref{eq:prime-power-units-constant} refers to odd $p$.

\subsection{Composite moduli and the Chinese remainder theorem}

For composite $M$, the Ramanujan sums attached to a unit target need not be nonpositive off the diagonal. If $M=p_1p_2$ with distinct odd primes $p_1$ and $p_2$, and $b\in\mathbb Z_M^*$ satisfies $\gcd(b-1,M)=1$, then $c_M(t(b-1))=\mu(p_1p_2)=1$. These positive terms are products of the negative local terms, and the natural way to organize them is the Chinese remainder theorem. For this purpose we pass from quadratic forms in $1_E$ to operator norms.

For an integer $q\geq2$ and $t\in\mathbb Z_q$, let $A^{q}_t$ be the operator on $\ell^2(\mathbb Z_q^d)$ with matrix entries $A^{q}_t(x,y)=1_{\{x\cdot y=t\}}$ for $x,y\in\mathbb Z_q^d$, let $J_q$ be the operator all of whose matrix entries equal $1$, and let $U^{q}_s$ be the operator with matrix entries $e_q(sx\cdot y)$. Here and below $\|T\|$ denotes the operator norm of $T$ on $\ell^2$. Then $\nu(t)=\langle A^{N}_t1_E,1_E\rangle$ and $\|J_q\|=q^d$, and by \eqref{eq:orthogonality},
\begin{equation}\label{eq:A-Fourier}
A^{q}_t=\frac{1}{q}\sum_{s\in\mathbb Z_q}e_q(-st)U^{q}_s=\frac{1}{q}J_q+\frac{1}{q}\sum_{s\neq0}e_q(-st)U^{q}_s.
\end{equation}
Since $\langle J_N1_E,1_E\rangle=|E|^2$, it follows that
\begin{equation}\label{eq:operator-to-nu}
\left|\nu(t)-\frac{|E|^2}{N}\right|\leq\left\|A^{N}_t-\frac{1}{N}J_N\right\||E|.
\end{equation}

We first record the operators that appear when \eqref{eq:pointwise-second-moment} is read as a matrix identity.

\begin{lemma}[Orbit projections]\label{lem:orbit-projections}
Let $q=p^a$ and $M=p^j$ with $1\leq j\leq a$. For $c\in\mathbb Z_M^*$ let $P_c$ be the operator on $\ell^2(\mathbb Z_q^d)$ with matrix $P_c(y,y')=1_{\{y\equiv cy'\pmod M\}}$, and for a subgroup $G$ of $\mathbb Z_M^*$ put $\Sigma_G=\sum_{c\in G}P_c$. Then the following hold.
\begin{enumerate}[label=(\roman*)]
\item $P_c^*=P_{c^{-1}}$, $P_cP_{c'}=(\frac{q}{M})^dP_{cc'}$, and $\|P_c\|=(\frac{q}{M})^d$.
\item The operator $\Pi_G=(\frac{M}{q})^d\frac{1}{|G|}\Sigma_G$ is an orthogonal projection.
\item If $G\leq G'$, then $\Pi_G\Pi_{G'}=\Pi_{G'}\Pi_G=\Pi_{G'}$, so $\Pi_G-\Pi_{G'}$ is an orthogonal projection whose range is orthogonal to that of $\Pi_{G'}$.
\end{enumerate}
\end{lemma}

\begin{proof}
The identity $P_c^*=P_{c^{-1}}$ is immediate from the definition. For $y,y''\in\mathbb Z_q^d$, the entry $(P_cP_{c'})(y,y'')$ is the number of $y'\in\mathbb Z_q^d$ with $y'\equiv c'y''\pmod M$ and $y\equiv cy'\pmod M$. The first congruence determines $y'$ modulo $M$, so it has $(\frac{q}{M})^d$ solutions, and it turns the second congruence into $y\equiv cc'y''\pmod M$. Hence
$$(P_cP_{c'})(y,y'')=\left(\frac{q}{M}\right)^d1_{\{y\equiv cc'y''\pmod M\}},$$
which is the second identity in (i). Taking $c'=c^{-1}$ we get $P_cP_c^*=(\frac{q}{M})^dP_1$, and $P_1$ is $(\frac{q}{M})^d$ times the orthogonal projection onto the functions on $\mathbb Z_q^d$ that depend only on the residue class modulo $M$, so $\|P_c\|^2=(\frac{q}{M})^{2d}$. For (ii), the operator $\Sigma_G$ is self-adjoint because $G=G^{-1}$, and by (i)
$$\Sigma_G^2=\left(\frac{q}{M}\right)^d\sum_{c,c'\in G}P_{cc'}=\left(\frac{q}{M}\right)^d|G|\Sigma_G,$$
so $\Pi_G$ is a self-adjoint idempotent. For (iii), if $G\leq G'$ then $cG'=G'$ for every $c\in G$, so $\Sigma_G\Sigma_{G'}=(\frac{q}{M})^d|G|\Sigma_{G'}$, which is the identity $\Pi_G\Pi_{G'}=\Pi_{G'}$. Taking adjoints, we obtain $\Pi_{G'}\Pi_G=\Pi_{G'}$, and the remaining assertions follow.
\end{proof}

\begin{proposition}[Local operator bounds]\label{prop:local-norm}
Let $q=p^a$, $d\geq2$ and $t\in\mathbb Z_q$. Then
\begin{equation}\label{eq:local-norm-general}
\left\|A^{q}_t-\frac{1}{q}J_q\right\|\leq q^{d-1}\sum_{j=1}^{a}\frac{\varphi(p^j)}{p^{\frac{jd}{2}}},
\end{equation}
and if $p\nmid t$, then
\begin{equation}\label{eq:local-norm-unit}
\left\|A^{q}_t-\frac{1}{q}J_q\right\|\leq q^{d-1}\sum_{j=1}^{a}p^{-j\frac{d-1}{2}}.
\end{equation}
\end{proposition}

\begin{proof}
We group the nonzero scalars in \eqref{eq:A-Fourier} according to $\gcd(s,q)=p^{a-j}$, $1\leq j\leq a$, and put $M=p^j$. Then $A^{q}_t-\frac{1}{q}J_q=\frac{1}{q}\sum_{j=1}^aV_j$, where
$$V_j=\sum_{b\in\mathbb Z_M^*}e_M(-bt)U^{q}_{p^{a-j}b}$$
has matrix entries
$$V_j(x,y)=\sum_{b\in\mathbb Z_M^*}e_M(b(x\cdot y-t)).$$
The computation in the proof of Lemma \ref{lem:pointwise-second-moment}, with $E$ replaced by $\mathbb Z_q^d$ and the sum over $x$ carried out first, shows that
$$(V_j^*V_j)(y,y')=\sum_{x\in\mathbb Z_q^d}\overline{V_j(x,y)}V_j(x,y')=q^d\sum_{c\in\mathbb Z_M^*}c_M(t(c-1))P_c(y,y'),$$
that is, $V_j^*V_j=q^dQ_j$ with $Q_j=\sum_{c\in\mathbb Z_M^*}c_M(t(c-1))P_c$. Consequently, $\|V_j\|^2=q^d\|Q_j\|$.

To prove \eqref{eq:local-norm-general} we use Lemma \ref{lem:orbit-projections}(i) and the bound $|c_M|\leq\varphi(M)$. They show that $\|Q_j\|\leq\varphi(M)^2(\frac{q}{M})^d$, hence $\|V_j\|\leq q^d\varphi(M)M^{-\frac{d}{2}}$, and summing over $j$ and dividing by $q$ proves \eqref{eq:local-norm-general}.

For \eqref{eq:local-norm-unit} suppose that $p\nmid t$, and let $G_j=\{c\in\mathbb Z_M^*:c\equiv1\pmod{p^{j-1}}\}$. This is a subgroup with $|G_1|=p-1$ and $|G_j|=p$ for $j\geq2$, and Lemma \ref{lem:prime-power-sign} shows that
$$Q_j=\varphi(M)P_1-p^{j-1}(\Sigma_{G_j}-P_1)=p^jP_1-p^{j-1}\Sigma_{G_j}.$$
By Lemma \ref{lem:orbit-projections}, $P_1=(\frac{q}{M})^d\Pi_{\{1\}}$ and $\Sigma_{G_j}=(\frac{q}{M})^d|G_j|\Pi_{G_j}$, so that
$$Q_j=\left(\frac{q}{M}\right)^d[p^j(\Pi_{\{1\}}-\Pi_{G_j})+(p^j-p^{j-1}|G_j|)\Pi_{G_j}].$$
The two projections in this expression have orthogonal ranges, and the coefficient $p^j-p^{j-1}|G_j|$ lies in $\{0,1\}$, so $\|Q_j\|\leq(\frac{q}{M})^dp^j=q^dM^{1-d}$. Hence $\|V_j\|\leq q^dM^{-\frac{d-1}{2}}$, and summing over $j$ proves \eqref{eq:local-norm-unit}.
\end{proof}

We now combine the local bounds. Write $N=\prod_{i=1}^rq_i$, where the $q_i=p_i^{a_i}$ are the prime-power factors of $N$. The Chinese remainder theorem provides a ring isomorphism $\mathbb Z_N\cong\prod_i\mathbb Z_{q_i}$, and hence a bijection $x\mapsto(x^{(i)})_{i}$ from $\mathbb Z_N^d$ onto $\prod_i\mathbb Z_{q_i}^d$, where $x^{(i)}$ is the reduction of $x$ modulo $q_i$. Since dot products reduce coordinatewise, $x\cdot y=t$ in $\mathbb Z_N$ if and only if $x^{(i)}\cdot y^{(i)}=t^{(i)}$ in $\mathbb Z_{q_i}$ for every $i$. Under the induced identification $\ell^2(\mathbb Z_N^d)\cong\bigotimes_i\ell^2(\mathbb Z_{q_i}^d)$ this reads
\begin{equation}\label{eq:tensor-decomposition}
A^{N}_t=\bigotimes_{i=1}^rA^{q_i}_{t^{(i)}}\text{ and }\frac{1}{N}J_N=\bigotimes_{i=1}^r\frac{1}{q_i}J_{q_i}.
\end{equation}

\begin{proof}[Proof of Theorem \ref{thm:Euler-pointwise}]
Write $A^{q_i}_{t^{(i)}}=\frac{1}{q_i}J_{q_i}+B_i$. By Proposition \ref{prop:local-norm}, $\|B_i\|\leq q_i^{d-1}\epsilon_{q_i}(t)$, and $\|\frac{1}{q_i}J_{q_i}\|=q_i^{d-1}$. Expanding the tensor product in \eqref{eq:tensor-decomposition}, with the tensor factors arranged in the order of the indices, we obtain
$$A^{N}_t-\frac{1}{N}J_N=\sum_{\emptyset\neq S\subseteq\{1,\ldots,r\}}\bigotimes_{i\in S}B_i\otimes\bigotimes_{i\notin S}\frac{1}{q_i}J_{q_i},$$
and since the operator norm of a tensor product is the product of the operator norms,
$$\left\|A^{N}_t-\frac{1}{N}J_N\right\|\leq\sum_{\emptyset\neq S}\prod_{i\in S}q_i^{d-1}\epsilon_{q_i}(t)\prod_{i\notin S}q_i^{d-1}=N^{d-1}\left[\prod_{i=1}^r(1+\epsilon_{q_i}(t))-1\right].$$
It remains to apply \eqref{eq:operator-to-nu}.
\end{proof}

\begin{corollary}[Unit covering over an arbitrary modulus]\label{cor:unit-covering-general}
Let $N\geq2$, $d\geq2$, $E\subset\mathbb Z_N^d$ and $t\in\mathbb Z_N^*$. Then
$$\left|\nu(t)-\frac{|E|^2}{N}\right|\leq|E|N^{d-1}\left[\prod_{p^a\Vert N}\left(1+\sum_{j=1}^{a}p^{-j\frac{d-1}{2}}\right)-1\right]\leq(\tau(N)-1)\frac{N^{d-1}}{p_0(N)^{\frac{d-1}{2}}}|E|.$$
Consequently, $\mathbb Z_N^*\subset\Pi(E)$ whenever
$$|E|>(\tau(N)-1)\frac{N^d}{p_0(N)^{\frac{d-1}{2}}}.$$
\end{corollary}

\begin{proof}
For a unit target the first inequality is Theorem \ref{thm:Euler-pointwise}. Expanding the product, we find
$$\prod_{p^a\Vert N}\left(1+\sum_{j=1}^ap^{-j\frac{d-1}{2}}\right)-1=\sum_{\substack{M\mid N\\M>1}}M^{-\frac{d-1}{2}},$$
a sum of $\tau(N)-1$ terms, each at most $p_0(N)^{-\frac{d-1}{2}}$. The covering assertion follows because the error is then smaller than the main term.
\end{proof}

When $N$ is a prime power, the direct estimate for $1_E$ in Theorem \ref{thm:prime-power-units} gains the additional factor $\sqrt{1-\frac{1}{p}}$.

\begin{remark}[The local cost of a target]\label{rem:local-cost}
If $p\nmid t$, both bounds of Proposition \ref{prop:local-norm} apply and we may use the smaller one. For odd $p$ the unit bound is smaller term by term, since $\sqrt{p^j}\leq\varphi(p^j)$. If $p\mid t$, only the general bound applies. For $d\geq3$ the corresponding local errors are $O(p^{-\frac{d-1}{2}})$ and $O(p^{-\frac{d-2}{2}})$ respectively, uniformly in $a$, while for $d=2$ and $p\mid t$ the local factor $\epsilon_{p^a}(t)$ equals $a(1-\frac{1}{p})$. Using the general bound at every prime recovers $\gamma_d(N)$, by \eqref{eq:gamma-Euler}.
\end{remark}

\section{A product-set application}
\label{section:product-set}

We now apply the divisor-line estimate to the sum of two product sets. This is the residue-ring analogue of the application in \cite{HIKR11} showing that $|A\cdot A+A\cdot A|>\frac{q}{2}$ whenever $A\subset\mathbb F_q$ has more than $q^{\frac{2}{3}}$ elements. The finite-field argument takes $E=A\times A$ and uses the fact that every punctured line through the origin meets $A\times A$ in at most $|A|$ points. Over a residue ring one has to control the corresponding lifted unit lines at every divisor level, together with the concentration of $A$ in congruence classes modulo that divisor.

For $A\subset\mathbb Z_N$, $M\mid N$ and $u\in\mathbb Z_M$ let
$$A_M(u)=|\{a\in A:a\equiv u\pmod M\}|,$$
and define the one-dimensional congruence energy
$$C_A(M)=\sum_{u\in\mathbb Z_M}A_M(u)^2.$$
For $z\in\mathbb Z_M^2$ let $l_{M,z}$ and $\kappa_M(z)$ be as in \eqref{eq:lifted-line-definition} and \eqref{eq:kappa-definition}, with $d=2$, and put
$$L_A(M)=\max_{z\in\mathbb Z_M^2}\kappa_M(z)|(A\times A)\cap l_{M,z}|.$$

\begin{theorem}[Two-product-set estimate]\label{thm:two-product-set}
Let $N\geq2$ and let $\emptyset\neq A\subset\mathbb Z_N$. Then
\begin{equation}\label{eq:two-product-set-main}
|A\cdot A+A\cdot A|\geq\frac{N}{1+\frac{1}{|A|^6}\displaystyle\sum_{\substack{M\mid N\\M>1}}M^2C_A(M)^2L_A(M)}.
\end{equation}
Consequently, if
\begin{equation}\label{eq:two-product-set-half-criterion}
\sum_{\substack{M\mid N\\M>1}}M^2C_A(M)^2L_A(M)<|A|^6,
\end{equation}
then $|A\cdot A+A\cdot A|>\frac{N}{2}$.
\end{theorem}

\begin{proof}
Set $E=A\times A\subset\mathbb Z_N^2$, so that $|E|=|A|^2$ and $\Pi(E)=A\cdot A+A\cdot A$. The reduction multiplicity of $E$ modulo $M$ factors as $E_M(u_1,u_2)=A_M(u_1)A_M(u_2)$, hence
$$C_E(M)=\sum_{u_1,u_2\in\mathbb Z_M}A_M(u_1)^2A_M(u_2)^2=C_A(M)^2,$$
and the quantity $L_E(M)$ in \eqref{eq:line-concentration} is exactly $L_A(M)$. Substituting these identities and $d=2$ into \eqref{eq:line-sensitive-Pi}, we arrive at \eqref{eq:two-product-set-main}. If \eqref{eq:two-product-set-half-criterion} holds, the denominator in \eqref{eq:two-product-set-main} is strictly smaller than $2$.
\end{proof}

The quantity $C_A(M)$ measures how much $A$ concentrates in residue classes modulo $M$, and $L_A(M)$ measures how much $A\times A$ concentrates on lifted lines. To see the effect of a single residue class, suppose that $3\mid N$ and take $A=3\mathbb Z_N$. Then $|A|=\frac{N}{3}$ and $A\cdot A+A\cdot A\subset3\mathbb Z_N$. The same obstruction occurs among units. If $A=\{a\in\mathbb Z_N^*:a\equiv1\pmod3\}$, then every element of $A\cdot A+A\cdot A$ is congruent to $2$ modulo $3$, so again the sum-product set has at most $\frac{N}{3}$ elements. In both examples $A$ lies in a single residue class modulo $3$, so that $C_A(3)=|A|^2$ takes its largest possible value, and the term $M=3$ in Theorem \ref{thm:two-product-set} accounts for the obstruction.

\subsection{The prime case}

The first specialization recovers the result of \cite{HIKR11} at the level of exponents.

\begin{corollary}[Prime modulus]\label{cor:product-prime}
Let $p$ be prime and let $\emptyset\neq A\subset\mathbb F_p$. Then
\begin{equation}\label{eq:product-prime-bound}
|A\cdot A+A\cdot A|\geq\frac{p}{1+\frac{p^2}{|A|^3}}.
\end{equation}
In particular, $|A\cdot A+A\cdot A|>\frac{p}{2}$ whenever $|A|>p^{\frac{2}{3}}$.
\end{corollary}

\begin{proof}
Write $a=|A|$. Let $k=(k_1,k_2)\neq0$ and suppose, say, that $k_1\neq0$. A point $sk$ of the punctured line through $k$ is then determined by its first coordinate $sk_1$, which is nonzero, and if $sk\in A\times A$, this coordinate belongs to $A\setminus\{0\}$. Suppose first that $0\notin A$. Every punctured line then meets $A\times A$ in at most $a$ points, and the zero orbit carries no mass, so $L_A(p)\leq a$. Since also $C_A(p)=a$, the claim follows from \eqref{eq:two-product-set-main}.

Suppose next that $0\in A$. The case $a=1$ is immediate, so let $a\geq2$ and put $F=(A\times A)\setminus\{(0,0)\}$. Then $|F|=a^2-1$, and by the observation above every punctured line meets $F$ in at most $a-1$ points. In \eqref{eq:line-sensitive-Pi}, applied to $F$ in place of $E$, there is only one divisor, with $C_F(p)=|F|$ and $L_F(p)\leq a-1$, and therefore
$$|\Pi(F)|\geq\frac{p}{1+\frac{p^2(a-1)}{(a^2-1)^2}}.$$
Since $(a-1)(a+1)^2\geq a^3$ for $a\geq2$, this implies \eqref{eq:product-prime-bound}, because every element of $\Pi(F)$ belongs to $A\cdot A+A\cdot A$.
\end{proof}

\subsection{A product of two primes}

The next example shows how the divisor corrections enter when $N=pq$ with distinct primes $p$ and $q$, in which case the relevant divisor levels are $p$, $q$ and $pq$.

\begin{corollary}[Semiprime modulus]\label{cor:product-semiprime}
Let $N=pq$, where $p$ and $q$ are distinct primes, and let $\emptyset\neq A\subset\mathbb Z_N^*$. Then
\begin{equation}\label{eq:product-semiprime-exact}
|A\cdot A+A\cdot A|\geq\frac{N}{1+\frac{p^2C_A(p)^3+q^2C_A(q)^3+N^2|A|^3}{|A|^6}}.
\end{equation}
Suppose, in addition, that for some $K\geq1$,
\begin{equation}\label{eq:semiprime-equidistribution}
C_A(p)\leq K\frac{|A|^2}{p}\text{ and }C_A(q)\leq K\frac{|A|^2}{q}.
\end{equation}
Then
\begin{equation}\label{eq:product-semiprime-balanced}
|A\cdot A+A\cdot A|\geq\frac{N}{1+K^3\left(\frac{1}{p}+\frac{1}{q}\right)+\frac{N^2}{|A|^3}}.
\end{equation}
In particular, if $K^3(\frac{1}{p}+\frac{1}{q})\leq\frac{1}{2}$ and $|A|^3>2N^2$, then $|A\cdot A+A\cdot A|>\frac{N}{2}$. Thus, for two large prime factors and quantitatively uniform reductions, the finite-field exponent $\frac{2}{3}$ persists.
\end{corollary}

\begin{proof}
Because $A\subset\mathbb Z_N^*$, every coordinate of every point of $A\times A$ is a unit modulo each divisor $M\in\{p,q,N\}$. A lifted unit line that meets $A\times A$ therefore comes from a vector $z$ with unit coordinates, on whose orbit the unit group acts freely. For such a line $\kappa_M(z)=1$ and $\mathcal O_M(z)=\{(u,cu):u\in\mathbb Z_M^*\}$ for some $c\in\mathbb Z_M^*$ depending on the line, and the Cauchy--Schwarz inequality yields
$$|(A\times A)\cap l_{M,z}|=\sum_{u\in\mathbb Z_M}A_M(u)A_M(cu)\leq\left(\sum_{u\in\mathbb Z_M}A_M(u)^2\right)^{\frac{1}{2}}\left(\sum_{u\in\mathbb Z_M}A_M(cu)^2\right)^{\frac{1}{2}}=C_A(M).$$
Therefore $L_A(M)\leq C_A(M)$. The diagonal line attains equality, since its intersection with $A\times A$ consists of the pairs of elements of $A$ that are congruent modulo $M$. For $M=N$ reduction is the identity, so $C_A(N)=|A|$, and substituting these bounds into Theorem \ref{thm:two-product-set} proves \eqref{eq:product-semiprime-exact}. Under \eqref{eq:semiprime-equidistribution} we have $\frac{p^2C_A(p)^3}{|A|^6}\leq\frac{K^3}{p}$, and similarly for $q$, while the contribution of $M=N$ is $\frac{N^2}{|A|^3}$. This proves \eqref{eq:product-semiprime-balanced} and the final assertion.
\end{proof}

\begin{remark}
For a set of units the reductions modulo $p$ occupy at most $p-1$ classes, so $C_A(p)\geq\frac{|A|^2}{p-1}$ by the Cauchy--Schwarz inequality. This explains the order of the term $\frac{1}{p}$ in \eqref{eq:product-semiprime-balanced}, and the same observation applies at $q$.
\end{remark}

\subsection{Prime powers}

For $N=p^\ell$ the divisor levels form a nested $p$-adic hierarchy.

\begin{corollary}[Prime-power product sets]\label{cor:product-prime-power}
Let $N=p^\ell$ and let $\emptyset\neq A\subset\mathbb Z_N^*$. Then
\begin{equation}\label{eq:product-prime-power}
|A\cdot A+A\cdot A|\geq\frac{N}{1+\frac{1}{|A|^6}\displaystyle\sum_{j=1}^{\ell}p^{2j}C_A(p^j)^3}.
\end{equation}
Consequently, $|A\cdot A+A\cdot A|>\frac{p^\ell}{2}$ whenever $\sum_{j=1}^{\ell}p^{2j}C_A(p^j)^3<|A|^6$.
\end{corollary}

\begin{proof}
As in the proof of Corollary \ref{cor:product-semiprime}, the assumption $A\subset\mathbb Z_N^*$ implies $L_A(p^j)\leq C_A(p^j)$ for every $1\leq j\leq\ell$, and Theorem \ref{thm:two-product-set} yields \eqref{eq:product-prime-power}.
\end{proof}

The congruence energy has two natural lower bounds. The diagonal contributes $|A|$, so $C_A(p^j)\geq|A|$, while the Cauchy--Schwarz inequality shows that $C_A(p^j)\geq\frac{|A|^2}{p^j}$, and in particular $C_A(N)=|A|$. Suppose that, for a constant $K\geq1$ and all $1\leq j\leq\ell$,
$$C_A(p^j)\leq K\max\left\{|A|,\frac{|A|^2}{p^j}\right\}.$$
If $p^j\leq|A|$, the $j$th summand in the denominator of \eqref{eq:product-prime-power}, divided by $|A|^6$, is at most $\frac{K^3}{p^j}$, and if $p^j>|A|$, it is at most $\frac{K^3p^{2j}}{|A|^3}$. Summing the two geometric progressions, we find
$$\frac{1}{|A|^6}\sum_{j=1}^{\ell}p^{2j}C_A(p^j)^3\leq K^3\left(\frac{1}{p-1}+\frac{N^2}{(1-p^{-2})|A|^3}\right).$$
Thus $|A|\geq N^{\frac{2}{3}}$ yields a positive proportion depending only on $K$, while more than half of the ring requires the right-hand side to be less than one. When $p=2$ this second requirement can never be met, and rightly so, since the sum of two products of units modulo a power of $2$ is always even.

\section{Prime and prime-power specializations}
\label{section:specializations}

We first specialize the radial and divisor-line formulas to a prime modulus, which makes the connection with \cite{HIKR11} explicit.

\subsection{The prime case}

Let $N=p$ be prime and, for $k\in\mathbb F_p^d\setminus\{0\}$, let $l_k=\{ak:a\in\mathbb F_p^*\}$ be the punctured line through $k$. Remark \ref{rem:rho-prime} and Theorem \ref{thm:radial-L2} yield
\begin{equation}\label{eq:prime-L2-specialization}
\sum_{t\in\mathbb F_p}\nu(t)^2\leq\frac{|E|^4}{p}+|E|p^{2d-1}\sum_{k\neq0}|E\cap l_k||\widehat{1_E}(k)|^2+\frac{p-1}{p}|E|^31_E(0).
\end{equation}

\begin{remark}\label{rem:cubic-origin-term}
In the normalization used here the zero-frequency contribution is $\frac{p-1}{p}|E|^31_E(0)$, which is the expression produced by the character calculation in the proof of the finite-field incidence theorem of Hart, Iosevich, Koh and Rudnev \cite{HIKR11}. Thus \eqref{eq:prime-L2-specialization} is the calculation behind the $L^2$ estimate in that paper.
\end{remark}

We record the line-sensitive consequence separately.

\begin{proposition}[Prime-modulus line bound]\label{prop:prime-line}
Let $\emptyset\neq E\subset\mathbb F_p^d$, suppose that $0\notin E$, and put
$$L(E)=\max_{k\neq0}|E\cap l_k|.$$
Then
\begin{equation}\label{eq:prime-line-Pi}
|\Pi(E)|\geq\frac{p}{1+\frac{p^dL(E)}{|E|^2}}.
\end{equation}
In particular, $|\Pi(E)|\geq\frac{p}{2}$ whenever $|E|\geq p^{\frac{d}{2}}\sqrt{L(E)}$.
\end{proposition}

\begin{proof}
There is only one divisor $M>1$, namely $M=p$. Since $0\notin E$, the zero orbit carries no mass, and for $z\neq0$ we have $\kappa_p(z)=1$ and $l_{p,z}=l_z$, so that $L_E(p)=L(E)$. Since also $C_E(p)=|E|$, substituting into \eqref{eq:line-sensitive-Pi} proves \eqref{eq:prime-line-Pi}.
\end{proof}

The trivial bound $L(E)\leq p-1$ leads to the cardinality-only specialization.

\begin{proposition}[Prime-modulus cardinality bound]\label{prop:prime-cardinality}
Let $E\subset\mathbb F_p^d$. Then
$$|\Pi(E)|\geq\frac{p|E|^2}{|E|^2+(p-1)p^d}.$$
Consequently, $|\Pi(E)|\geq\frac{p}{2}$ whenever $|E|\geq p^{\frac{d}{2}}\sqrt{p-1}$, and in particular $|\Pi(E)|>\frac{p}{2}$ whenever $|E|\geq p^{\frac{d+1}{2}}$.
\end{proposition}

\begin{proof}
For prime $p$ we have $\beta_d(p)=\frac{p-1}{p^d}$, and substituting into \eqref{eq:Pi-lower-main} we obtain
$$|\Pi(E)|\geq\frac{p}{1+\frac{p^{2d}}{|E|^2}\cdot\frac{p-1}{p^d}}=\frac{p|E|^2}{|E|^2+(p-1)p^d}.$$
The remaining assertions follow at once.
\end{proof}

The exponent in Proposition \ref{prop:prime-cardinality} is the exponent in \eqref{eq:intro-field-cover}, but the two conclusions differ because they come from different estimates. The pointwise estimate in \cite{HIKR11} states that for $t\neq0$,
\begin{equation}\label{eq:HIKR-pointwise}
\nu(t)=\frac{|E|^2}{p}+R(t),\text{ where }|R(t)|\leq|E|p^{\frac{d-1}{2}}.
\end{equation}
If $|E|>p^{\frac{d+1}{2}}$, the main term is larger than the error term, so $\nu(t)>0$ for every $t\neq0$ and $\mathbb F_p^*\subset\Pi(E)$. The $L^2$ and pointwise arguments thus share the cardinality exponent, while the pointwise argument yields the stronger covering conclusion. Theorem \ref{thm:prime-power-units} with $\ell=1$ reproduces \eqref{eq:HIKR-pointwise} with the additional factor $\sqrt{1-\frac{1}{p}}$, and Proposition \ref{prop:prime-line} shows why the line term is worth keeping, since for sets with small $L(E)$ the positive-proportion threshold improves from $p^{\frac{d+1}{2}}$ to $p^{\frac{d}{2}}\sqrt{L(E)}$.

The estimate \eqref{eq:HIKR-pointwise} concerns nonzero targets, and the zero target behaves differently. The corresponding bound in \cite{HIKR11} at $t=0$ is of order $|E|p^{\frac{d}{2}}$, and Corollary \ref{cor:pointwise-cardinality} with $N=p$ shows that
\begin{equation}\label{eq:prime-zero-cardinality}
\left|\nu(t)-\frac{|E|^2}{p}\right|\leq(p-1)p^{\frac{d}{2}-1}|E|
\end{equation}
for every $t\in\mathbb F_p$, so $|E|>(p-1)p^{\frac{d}{2}}$ implies $\Pi(E)=\mathbb F_p$. Proposition \ref{prop:zero-target-barrier} identifies the exact operator norm at $t=0$, and Proposition \ref{prop:all-dim-sharpness} provides sets that avoid zero at the corresponding cardinality scale. A bound on the number of points on each line leads to a different conclusion.

\begin{proposition}[Prime-modulus pointwise line bound]\label{prop:prime-pointwise-line}
Let $E\subset\mathbb F_p^d$ with $0\notin E$, and let $L(E)=\max_{k\neq0}|E\cap l_k|$. Then for every $t\in\mathbb F_p$, the target $t=0$ included,
\begin{equation}\label{eq:prime-pointwise-line}
\left|\nu(t)-\frac{|E|^2}{p}\right|\leq|E|p^{\frac{d-2}{2}}\sqrt{(p-1)L(E)}.
\end{equation}
In particular, if $E$ is contained in a sphere $\{x\in\mathbb F_p^d:x\cdot x=r\}$ with $r\neq0$, then $\Pi(E)=\mathbb F_p$ whenever $|E|>\sqrt{2(p-1)}p^{\frac{d}{2}}$.
\end{proposition}

\begin{proof}
We apply Corollary \ref{cor:pointwise-line} with the single divisor $M=p$, for which $\varphi(p)=p-1$, and since $0\notin E$ and $l_{p,0}=\{0\}$, also $L_E(p)=L(E)$. If $E$ lies on the sphere $x\cdot x=r\neq0$ and $k\neq0$, the points $ak$ of $l_k$ on the sphere satisfy $a^2(k\cdot k)=r$, which has at most two solutions $a$ when $k\cdot k\neq0$ and none otherwise. Thus $L(E)\leq2$, and \eqref{eq:prime-pointwise-line} shows that $\nu(t)>0$ for every $t$ once $|E|>\sqrt{2(p-1)}p^{\frac{d}{2}}$.
\end{proof}

For a subset of a sphere the zero target is therefore reached at the scale $p^{\frac{d+1}{2}}$, the same scale at which \eqref{eq:HIKR-pointwise} covers the nonzero targets, whereas for $d=3$ there are sets of size $cp^{\frac{5}{2}}$, far above that scale, with no orthogonal pairs at all (Proposition \ref{prop:MW-sharpness}).

\subsection{The prime-power case}

Let $q=p^\ell$ with $\ell\geq1$. The divisor-line formula involves the moduli $p,p^2,\ldots,p^\ell$, and at the scale $M=p^j$ the set $l_{p^j,z}$ is the full inverse image in $\mathbb Z_q^d$ of the unit orbit of $z$ modulo $p^j$. Remark \ref{rem:stabilizer-specializations} computes the stabilizer at each $p$-adic depth, and the cardinality factor can be evaluated explicitly.

\begin{proposition}[Prime-power cardinality scale]\label{prop:prime-power-scale}
Let $d\geq2$ and $q=p^\ell$. Then
\begin{equation}\label{eq:beta-prime-power}
\beta_d(q)=\left(1-\frac{1}{p}\right)\sum_{j=1}^\ell p^{-j(d-1)}=p^{-(d-1)}\left(1-\frac{1}{p}\right)\frac{1-p^{-\ell(d-1)}}{1-p^{-(d-1)}}.
\end{equation}
Consequently, $|\Pi(E)|\geq\frac{q}{2}$ whenever $|E|\geq c_{p,d,\ell}q^{d-\frac{d-1}{2\ell}}$, where
\begin{equation}\label{eq:prime-power-constant}
c_{p,d,\ell}=\left(\left(1-\frac{1}{p}\right)\frac{1-p^{-\ell(d-1)}}{1-p^{-(d-1)}}\right)^{\frac{1}{2}}.
\end{equation}
For fixed $p$ and $d$, the constants $c_{p,d,\ell}$ are bounded above and below by positive constants independent of $\ell$.
\end{proposition}

\begin{proof}
The divisors of $p^\ell$ larger than one are the powers $p^j$ with $1\leq j\leq\ell$, and since $\varphi(p^j)=(1-\frac{1}{p})p^j$,
$$\frac{\varphi(p^j)}{p^{jd}}=\left(1-\frac{1}{p}\right)p^{-j(d-1)}.$$
Summing the geometric progression proves \eqref{eq:beta-prime-power}. Since
$$q^dp^{-\frac{d-1}{2}}=p^{\ell d-\frac{d-1}{2}}=q^{d-\frac{d-1}{2\ell}},$$
the identity $q^d\sqrt{\beta_d(q)}=c_{p,d,\ell}q^{d-\frac{d-1}{2\ell}}$ follows, and Corollary \ref{cor:positive-proportion} yields the conclusion. The final statement is evident from \eqref{eq:prime-power-constant}.
\end{proof}

The connection with the proof in \cite{CIP12} is also structural. Covert, Iosevich and Pakianathan decompose the nonzero scalar variable according to its $p$-adic valuation, and at valuation $i$ their diagonal estimate involves the quantity
$$\sum_{u\in\mathbb Z_{p^{\ell-i}}^d}E_{p^{\ell-i}}(u)^2=C_E(p^{\ell-i}),$$
which they bound by its worst case $p^{id}|E|$. They gain additional pointwise information from the fact that the remaining off-diagonal contribution is nonpositive when the target $t$ is a unit. The $L^2$ argument of Section \ref{section:Erdos} does not use this sign, since after summation in $t$ there is no sign to use, and it keeps instead both $C_E(p^j)$ and the stabilizer-weighted intersections with the lifted unit lines modulo $p^j$. The pointwise argument of Section \ref{section:pointwise} uses the sign at every $p$-adic level. Indeed, Lemma \ref{lem:prime-power-sign} says that the Ramanujan sums $c_{p^j}(t(b-1))$ are nonpositive for $b\neq1$ when $p\nmid t$, and the diagonal that survives is $\varphi(p^j)C_E(p^j)$. The two approaches therefore keep different information, the $L^2$ formula being sensitive to geometric nonconcentration at each $p$-adic scale and the pointwise formula yielding unit covering.

We now compare the conclusions. Covert, Iosevich and Pakianathan \cite{CIP12} proved that $\mathbb Z_q^*\subset\Pi(E)$ whenever
\begin{equation}\label{eq:CIP-comparison}
|E|\gg\ell q^{d-\frac{d-1}{2\ell}},
\end{equation}
and Nica \cite{Nica17} obtained unit covering for odd $p$ at the same power of $q$ with constant one, uniformly in $\ell$. In our argument the improvement over \eqref{eq:CIP-comparison} comes down to summing the geometric progression in \eqref{eq:prime-power-units-error}.

The examples in \cite{CIP12} lift totally isotropic subspaces of $\mathbb F_p^d$, that is, subspaces on which the dot product vanishes identically. If such a subspace has dimension $k$, its full inverse image in $\mathbb Z_q^d$ has $p^k(\frac{q}{p})^d$ elements, and all of its dot products are divisible by $p$. In odd dimension one can take $k=\frac{d-1}{2}$, and in even dimension $k=\frac{d}{2}$ when the form splits into hyperbolic planes. Proposition \ref{prop:odd-obstruction} uses several translates of an isotropic subspace instead. In odd dimension its size is comparable to $q^{d-\frac{d-1}{2\ell}}$ and its dot products occupy fewer than half of the residues modulo $q$. The same example misses a unit, since all of its dot products reduce modulo $p$ to a single coset of the nonzero squares.

Lichtin \cite{Lichtin26} proved a later pointwise theorem that is uniform in $\ell\geq2$. If $p$ is sufficiently large and
$$E\subset\mathbb Z_q^d\setminus(p\mathbb Z_q)^d,$$
a density condition of the form $\frac{|E|}{q^d}\geq Cp^{-\frac{d-1}{2}}$ implies that $\nu(t)=\frac{|E|^2}{q}(1+o(1))$ for every unit $t$ \cite[Theorem 1.1]{Lichtin26}, where the asymptotic is for large $p$. For arbitrary $E$, the explicit bound \eqref{eq:prime-power-units-error} yields a relative error tending to zero whenever $\frac{|E|}{q^d}p^{\frac{d-1}{2}}$ tends to infinity.

The positive-density result of Nguyen Van The and Vinh for ordinary dot products specializes, for $q=p^\ell$ with $p$ odd, to the statement that $|\Pi(E)|\gg q$ whenever $|E|\gg\sqrt{\ell+1}q^{d-\frac{d-1}{2\ell}}$, and their conclusion holds, more precisely, on average for the pinned dot-product sets. Proposition \ref{prop:prime-power-scale}, together with \eqref{eq:pinned-average-beta}, has the same power of $q$, removes the factor $\sqrt{\ell+1}$, provides the explicit lower bound $\frac{q}{2}$, and requires no oddness assumption. The improvement comes from summing the exact geometric progression in \eqref{eq:beta-prime-power} instead of replacing every $p$-adic level by the same worst-case contribution.

Nguyen Van The and Vinh also proved \cite{TheVinh22} that, when $d\geq3$, $\Pi(E)=\mathbb Z_q$ whenever $|E|>(\ell+1)q^{d-\frac{d-2}{2\ell}}$, for odd prime powers in the range of their theorem. Corollary \ref{cor:whole-ring-comparison} replaces the factor $\ell+1$ by a constant independent of $\ell$ and applies at $p=2$ as well, and Proposition \ref{prop:all-dim-sharpness} shows that for odd $p$ the power $d-\frac{d-2}{2\ell}$ is sharp in every dimension $d\geq3$.

The estimates in Theorem \ref{thm:line-sensitive} and Corollary \ref{cor:pointwise-line} keep track of how $E$ is distributed on the lifted lines modulo $p^j$, and in the second-moment bound a smaller number of pairs of points in the same residue class improves the estimate as well.

\section{Arithmetic obstructions and sharpness}
\label{section:obstructions}

We begin with the elementary obstruction that rules out a uniform exponent below the ambient dimension.

\begin{proposition}[No uniform exponent below the ambient dimension]\label{prop:no-uniform-alpha}
Fix $d\geq1$ and $\alpha<d$. There are arbitrarily large squarefree integers $N$ and sets $E\subset\mathbb Z_N^d$ such that $|E|\geq N^\alpha$ but $|\Pi(E)|\leq\frac{N}{3}$.
\end{proposition}

\begin{proof}
Let $N=3Q$, where $Q$ is squarefree, coprime to $3$, and tends to infinity, and let $E=(3\mathbb Z_N)^d$. The ideal $3\mathbb Z_N$ has $\frac{N}{3}$ elements, so $|E|=(\frac{N}{3})^d$. If $x=3u$ and $y=3v$, then $x\cdot y=9u\cdot v$ is divisible by $3$ in $\mathbb Z_N$, hence $\Pi(E)\subset3\mathbb Z_N$ and $|\Pi(E)|\leq\frac{N}{3}$. Since $\alpha<d$, we have $(\frac{N}{3})^d\geq N^\alpha$ for all sufficiently large $N$.
\end{proof}

The next construction shows that the dependence on the least prime divisor in Corollaries \ref{cor:least-prime-general} and \ref{cor:squarefree-large-primes} has the correct power in odd dimensions, and that the exponent in Proposition \ref{prop:prime-power-scale} is sharp for the conclusion $|\Pi(E)|\geq\frac{N}{2}$. We first prove a self-contained lemma over finite fields.

\begin{lemma}[A maximal isotropic subspace in odd dimension]\label{lem:Witt}
Let $p$ be an odd prime and let $d=2m+1$. There exist linearly independent vectors $h_1,\ldots,h_m,v\in\mathbb F_p^d$ such that, for all $1\leq i,j\leq m$,
\begin{equation}\label{eq:isotropic-relations}
h_i\cdot h_j=h_i\cdot v=0\text{ and }v\cdot v\neq0.
\end{equation}
\end{lemma}

\begin{proof}
Throughout the proof $Q(x)=x\cdot x$. We first show that every nondegenerate quadratic space of dimension at least three over $\mathbb F_p$ contains a nonzero isotropic vector, that is, a nonzero vector $x$ with $Q(x)=0$. Since $p$ is odd, the form can be diagonalized, so there is an orthogonal basis $e_1,e_2,\ldots$ of the space with $Q(e_i)\neq0$ for every $i$, and on the span of $e_1,e_2,e_3$ the form becomes $ax^2+by^2+cz^2$ with $a,b,c\in\mathbb F_p^*$. The squares in $\mathbb F_p$, zero included, form a set of $\frac{p+1}{2}$ elements, so the sets $\{ax^2:x\in\mathbb F_p\}$ and $\{-c-by^2:y\in\mathbb F_p\}$ both have $\frac{p+1}{2}$ elements and must intersect. Thus $ax^2+by^2+c=0$ for some $x,y\in\mathbb F_p$, and $xe_1+ye_2+e_3$ is a nonzero isotropic vector.

If $m=0$, we take any nonzero vector $v$. If $m\geq1$, we choose a nonzero vector $h_1$ with $Q(h_1)=0$. Since the bilinear form is nondegenerate, there is a vector $w$ with $h_1\cdot w=1$, and we set
$$w_1=w-\frac{Q(w)}{2}h_1.$$
Then $Q(w_1)=Q(w)-Q(w)(h_1\cdot w)=0$ and $h_1\cdot w_1=1$, so the plane spanned by $h_1$ and $w_1$ is a nondegenerate hyperbolic plane, and its orthogonal complement is a nondegenerate quadratic space of dimension $d-2$. As long as the remaining dimension is at least three, the same argument splits off another hyperbolic plane, and after $m$ steps the space has become the orthogonal sum of $m$ hyperbolic planes and a nondegenerate line. We choose $h_i$ to be one isotropic basis vector of the $i$th hyperbolic plane and $v$ a nonzero vector of the final line, and the orthogonal decomposition yields \eqref{eq:isotropic-relations}.
\end{proof}

\begin{proposition}[Odd-dimensional local obstruction]\label{prop:odd-obstruction}
Let $d=2m+1$ and let $p$ be an odd prime divisor of $N$. There exists a set $E\subset\mathbb Z_N^d$ such that
\begin{equation}\label{eq:obstruction-size}
|E|=\frac{p-1}{2}p^m\left(\frac{N}{p}\right)^d\asymp\frac{N^d}{p^{\frac{d-1}{2}}}
\end{equation}
and
\begin{equation}\label{eq:obstruction-dot-products}
|\Pi(E)|\leq\frac{p-1}{2p}N<\frac{N}{2}.
\end{equation}
\end{proposition}

\begin{proof}
Let $h_1,\ldots,h_m,v$ be as in Lemma \ref{lem:Witt} and let $H=\operatorname{span}\{h_1,\ldots,h_m\}$. Then $H$ is totally isotropic, $v$ is orthogonal to $H$, and $c=v\cdot v\neq0$. Let $S\subset\mathbb F_p^*$ be the subgroup of nonzero squares and put
$$A=H+Sv=\{h+sv:h\in H,s\in S\}.$$
Since $v\notin H$, the representation $h+sv$ is unique, and $|A|=|H||S|=p^m\frac{p-1}{2}$. For $h,h'\in H$ and $s,s'\in S$ the relations \eqref{eq:isotropic-relations} show that
$$(h+sv)\cdot(h'+s'v)=css',$$
and since $S$ is a multiplicative subgroup, every dot product of two elements of $A$ lies in $cS$, a set of $\frac{p-1}{2}$ elements.

Let $E=\{x\in\mathbb Z_N^d:x\equiv a\pmod p\text{ for some }a\in A\}$ be the full inverse image of $A$ under reduction modulo $p$. Every fiber of the reduction has $(\frac{N}{p})^d$ elements, which proves \eqref{eq:obstruction-size}. If $t\in\Pi(E)$, the reduction of $t$ modulo $p$ lies in $cS$, and the inverse image of $cS$ in $\mathbb Z_N$ has $\frac{N}{p}|cS|=\frac{p-1}{2p}N$ elements, which proves \eqref{eq:obstruction-dot-products}.
\end{proof}

\begin{remark}\label{rem:sharp-scale}
For odd $d$, Proposition \ref{prop:odd-obstruction} shows that the scale
$$\frac{N^d}{p_0(N)^{\frac{d-1}{2}}}$$
in the least-prime-divisor estimates cannot, in general, be improved by a power of $p_0(N)$. In the range where the least prime divisor controls $\beta_d(N)$, the sufficient condition in Corollary \ref{cor:squarefree-large-primes} differs from this obstruction only by the factor $\sqrt{\omega(N)}$. If $N=q=p^\ell$, the construction has size
$$|E|\asymp q^dp^{-\frac{d-1}{2}}=q^{d-\frac{d-1}{2\ell}}$$
and satisfies $|\Pi(E)|<\frac{q}{2}$, which proves sharpness for the conclusion that at least half of the ring occurs.

A small change yields sharpness in the exponent for the conclusion $|\Pi(E)|\geq cN$ with any fixed $c>0$. Let $g$ generate $\mathbb F_p^*$, and in the proof of Proposition \ref{prop:odd-obstruction} replace $S$ by
$$S=\{g^j:0\leq j<L\},\text{ where }L=\left\lfloor\frac{p}{\log p}\right\rfloor.$$
For sufficiently large $p$ the set $S$ has $L$ elements, and the products of two of its elements are among the powers $g^j$ with $0\leq j\leq2L-2$, so $|S\cdot S|\leq2L-1$. The lift of $H+Sv$ therefore satisfies
$$|E|=p^mL\left(\frac{N}{p}\right)^d\asymp\frac{N^d}{p^{\frac{d-1}{2}}\log p}\text{ and }\frac{|\Pi(E)|}{N}\leq\frac{2L-1}{p}.$$
The last quantity tends to zero as $p$ tends to infinity, and taking $N=p^\ell$ with $\ell$ fixed rules out a saving by any fixed power of $p$ in the positive-proportion threshold.
\end{remark}

We now turn to the whole-ring exponent $\frac{d-2}{2}$ of Corollary \ref{cor:pointwise-cardinality} and of \eqref{eq:TheVinh-whole-ring-general}. The loss of $\sqrt{p_0(N)}$ relative to the unit-covering exponent occurs at the targets divisible by $p_0(N)$, and at the target $t=0$ over a prime field it is a property of the operator $A^p_0$ rather than of the argument.

\begin{proposition}[The zero target over a prime field]\label{prop:zero-target-barrier}
Let $N=p$ be prime and let $A^p_0$ be the operator on $\ell^2(\mathbb F_p^d)$ with matrix $1_{\{x\cdot y=0\}}$. Then
\begin{equation}\label{eq:zero-target-norm}
\left\|A^p_0-\frac{1}{p}J_p\right\|=(p-1)p^{\frac{d}{2}-1},
\end{equation}
and the norm is attained exactly on the functions $f$ satisfying $f(cy)=f(y)$ for every $c\in\mathbb F_p^*$ and $y\in\mathbb F_p^d$, that is, on the functions that are constant on every punctured line through the origin. In particular, the bound \eqref{eq:prime-zero-cardinality} is the best estimate of the form $|\nu(0)-\frac{|E|^2}{p}|\leq C|E|$ that can be obtained from the operator norm.
\end{proposition}

\begin{proof}
By \eqref{eq:A-Fourier}, $A^p_0-\frac{1}{p}J_p=\frac{1}{p}V$ with $V=\sum_{s\in\mathbb F_p^*}U^p_s$. The computation in the proof of Proposition \ref{prop:local-norm}, with $q=M=p$ and $t=0$, shows that
$$V^*V=p^d\sum_{c\in\mathbb F_p^*}c_p(0)P_c=p^d(p-1)\Sigma_{\mathbb F_p^*}=p^d(p-1)^2\Pi_{\mathbb F_p^*},$$
where $\Pi_{\mathbb F_p^*}$ is the orthogonal projection of Lemma \ref{lem:orbit-projections}(ii) onto the functions invariant under multiplication by $\mathbb F_p^*$. Hence $\|V\|^2=p^d(p-1)^2$, and $\|Vf\|=\|V\|\|f\|$ if and only if $f$ lies in the range of $\Pi_{\mathbb F_p^*}$. Dividing by $p$ we obtain \eqref{eq:zero-target-norm}, and the last assertion follows from \eqref{eq:operator-to-nu}.
\end{proof}

If $E$ is a union of punctured lines through the origin, then $1_E$ lies in the extremal subspace of Proposition \ref{prop:zero-target-barrier}, and whether $0\in\Pi(E)$ becomes a question about the image $\overline E$ of $E$ in the projective space $\mathbb P^{d-1}(\mathbb F_p)$ of lines through the origin, where we write $[x]$ for the point represented by a nonzero vector $x$. Consider the orthogonality graph of $\mathbb P^{d-1}(\mathbb F_p)$, in which two distinct points are adjacent when they are orthogonal, and call a point absolute if it is orthogonal to itself. Then $0\notin\Pi(E)$ if and only if $\overline E$ contains no two orthogonal points and no absolute point, that is, if and only if $\overline E$ is an independent set of non-absolute points in this graph. For $d=3$ the orthogonality graph is the Erd\H{o}s--R\'enyi polarity graph $ER_p$, and its independence number $\alpha(ER_p)$, the largest size of a set of pairwise nonadjacent vertices, is known to be of order $p^{\frac{3}{2}}$. Mubayi and Williford \cite{MW07} proved that $\alpha(ER_p)\geq cp^{\frac{3}{2}}$ for an absolute constant $c>0$, which matches the eigenvalue upper bound up to the constant, and this leads to the following result.

\begin{proposition}[Sharpness of the whole-ring exponent in three dimensions]\label{prop:MW-sharpness}
There is an absolute constant $c>0$ with the following property. For every odd prime $p$ there is a set $A\subset\mathbb F_p^3$ with
\begin{equation}\label{eq:MW-size}
|A|\geq cp^{\frac{5}{2}}\text{ and }x\cdot y\neq0\text{ for all }x,y\in A.
\end{equation}
Consequently, if $p$ is an odd prime divisor of $N$ and
$$E=\{x\in\mathbb Z_N^3:x\equiv a\pmod p\text{ for some }a\in A\},$$
then $|E|\geq c\frac{N^3}{p^{\frac{1}{2}}}$ and $\Pi(E)\cap p\mathbb Z_N=\emptyset$.
\end{proposition}

\begin{proof}
Let $I$ be an independent set in $ER_p$ with $|I|\geq c'p^{\frac{3}{2}}$, as in \cite{MW07}. The absolute points, that is, the points $[x]$ with $x\cdot x=0$, form a conic with $p+1$ points. Removing them from $I$ leaves an independent set $I'$ of non-absolute points with $|I'|\geq c'p^{\frac{3}{2}}-p-1\geq\frac{c'}{2}p^{\frac{3}{2}}$ for large $p$, and for the finitely many remaining $p$ we may take $I'$ to be a single non-absolute point after decreasing $c$. Let $A$ be the set of all nonzero vectors representing points of $I'$, so that $|A|=(p-1)|I'|$. If $x,y\in A$ represent distinct points, then $x\cdot y\neq0$ because $I'$ is independent, and if they represent the same point, then $y=\lambda x$ with $\lambda\neq0$ and $x\cdot y=\lambda(x\cdot x)\neq0$ because the point is not absolute. This proves \eqref{eq:MW-size}. For the lift, every fiber of reduction modulo $p$ has $(\frac{N}{p})^3$ elements, so $|E|=(\frac{N}{p})^3|A|$, and for all $x,y\in E$ the dot product $x\cdot y$ reduces modulo $p$ to the dot product of two elements of $A$, which is nonzero.
\end{proof}

The three-dimensional example yields the obstruction in every higher odd dimension as well, while the even-dimensional argument starts from a plane. The planar construction appears in Iosevich and Senger \cite[Lemma 3.1]{IS08}, and their higher-dimensional construction \cite[Lemma 3.2]{IS08} works over finite fields of suitable square order. For prime fields, Bennett \cite[Theorem 2.4]{Ben18} constructed sets of size of order $p^{\frac{d+2}{2}}$ in $\mathbb F_p^d$ with no zero dot product, taking all the lines through the origin that meet a small cube of integer points. We give a different argument, valid over all odd prime fields, which are the fields that arise upon reduction modulo a prime divisor of $N$. It produces a constant that does not depend on the dimension.

\begin{proposition}[The whole-ring exponent in all dimensions]\label{prop:all-dim-sharpness}
Let $d\geq2$ and let $p$ be an odd prime divisor of $N$. There are a constant $c_d>0$, independent of $p$ and $N$, and a set $E\subset\mathbb Z_N^d$ such that
$$|E|\geq c_d\frac{N^d}{p^{\frac{d-2}{2}}}\text{ and }\Pi(E)\cap p\mathbb Z_N=\emptyset.$$
In particular, for $d\geq3$ and $N=p^\ell$, the power of $p$ in Corollary \ref{cor:whole-ring-comparison} cannot be improved.
\end{proposition}

\begin{proof}
We work first over $\mathbb F_p$. Let $r=2$ when $d$ is even and $r=3$ when $d$ is odd. The proof of Lemma \ref{lem:Witt} splits off a hyperbolic plane whenever the remaining dimension is at least three, and we stop when the remaining space $W$ has dimension $r$. Choose one isotropic basis vector from each of the $\frac{d-r}{2}$ hyperbolic planes, and let $H$ be their span. Then $H$ is totally isotropic, $H$ is orthogonal to $W$, and $H\cap W=\{0\}$, so for $h,h'\in H$ and $w,w'\in W$ we have
$$(h+w)\cdot(h'+w')=w\cdot w'.$$
It therefore suffices to find a set $B\subset W$ with $|B|\geq cp^{\frac{r}{2}+1}$ and with every dot product of two of its elements nonzero.

When $r=2$, perpendicularity is an involution on the $p+1$ lines of $W$, and its fixed lines are the isotropic ones. There are at most two of them, since the restriction of the form to $W$ is a nondegenerate binary quadratic form, so the remaining lines fall into pairs of mutually perpendicular lines. We choose one line from each pair and let $B$ be the union of their nonzero vectors, a set of at least $\frac{(p-1)^2}{2}$ elements. Two vectors on chosen lines are never orthogonal, including when they lie on the same line, because no chosen line is isotropic and no two chosen lines are perpendicular.

When $r=3$, the form on $W$ agrees with the standard ternary form up to an invertible change of coordinates and multiplication by a nonzero scalar. To see this, split one hyperbolic plane off each of the two ternary forms as in Lemma \ref{lem:Witt}. In suitable coordinates the two quadratic forms become $2xy+az^2$ and $2xy+bz^2$ with $a,b\neq0$, and multiplying the first form by $\frac{b}{a}$ and rescaling $x$ turns it into the second. Since $p$ is odd, polarization yields the same equivalence for the bilinear forms. Orthogonality is preserved under these operations, so Proposition \ref{prop:MW-sharpness} supplies the required set $B$ in $W$.

The set $A=H+B$ now has no zero dot product, and
$$|A|=p^{\frac{d-r}{2}}|B|\geq c_dp^{\frac{d}{2}+1}.$$
We take $E$ to be its full inverse image under reduction modulo $p$. Every fiber has $(\frac{N}{p})^d$ elements, and every dot product of two elements of $E$ reduces to a nonzero element of $\mathbb F_p$, which proves both assertions. Since $(p-1)^2\geq\frac{4}{9}p^2$ for $p\geq3$, the argument shows that $c_d$ can be taken to be the smaller of $\frac{2}{9}$ and the constant of Proposition \ref{prop:MW-sharpness}, independently of $d$.
\end{proof}

Proposition \ref{prop:all-dim-sharpness} gives a constant independent of $d$, but its proof uses the decomposition into hyperbolic planes from Lemma \ref{lem:Witt}, which requires $p$ to be odd, and, in odd dimensions, the independent sets of \cite{MW07}. The construction of Bennett \cite{Ben18} mentioned above avoids both. We use it to extend the sharpness in Proposition \ref{prop:all-dim-sharpness} to every prime divisor $p$ of $N$, including $p=2$, with an explicit constant depending on $d$.

\begin{proposition}\label{prop:primitive-box-sharpness}
Let $d\geq2$, let $p$ be a prime divisor of $N$, and put
$$\eta_d=2^{-\frac{3d+6}{2}}d^{-\frac{d}{2}}.$$
There is a set $E\subset\mathbb Z_N^d$ such that
$$|E|\geq\eta_d\frac{N^d}{p^{\frac{d-2}{2}}}\text{ and }\Pi(E)\cap p\mathbb Z_N=\emptyset.$$
In particular, for $d\geq3$ and $N=p^\ell$, the power of $p$ in Corollary \ref{cor:whole-ring-comparison} cannot be improved.
\end{proposition}

\begin{proof}
We work first over $\mathbb F_p$ and construct a set $A\subset\mathbb F_p^d$ such that
\begin{equation}\label{eq:primitive-box-A}
|A|\geq\eta_dp^{\frac{d+2}{2}}\text{ and }x\cdot y\neq0\text{ for all }x,y\in A.
\end{equation}

\emph{The case $p\geq d+1$.} Put
$$n=\left\lfloor\sqrt{\frac{p-1}{d}}\right\rfloor\text{ and }B=\{v\in\{1,\ldots,n\}^d:\gcd(v_1,\ldots,v_d)=1\},$$
for $v\in B$ let $\overline v\in\mathbb F_p^d$ denote its reduction modulo $p$, and let
$$A=\{a\overline v:a\in\mathbb F_p^*,\ v\in B\}.$$
Since $p-1\geq d$, we have $n\geq1$, and since $n^2\leq\frac{p-1}{d}<p$, the first coordinate of $\overline v$ is nonzero for every $v\in B$.

For every $v,w\in B$ the integer $v\cdot w$ satisfies
$$0<d\leq v\cdot w\leq dn^2\leq p-1,$$
so that $\overline v\cdot\overline w\neq0$ in $\mathbb F_p$. Every dot product of two elements of $A$ has the form $(a\overline v)\cdot(b\overline w)=ab(\overline v\cdot\overline w)$ with $a,b\in\mathbb F_p^*$ and $v,w\in B$, and is therefore nonzero.

We next show that the punctured lines $\{a\overline v:a\in\mathbb F_p^*\}$, $v\in B$, are pairwise disjoint. Suppose that $a\overline v=b\overline w$ for some $a,b\in\mathbb F_p^*$ and $v,w\in B$, so that $\overline v=c\overline w$ with $c=a^{-1}b$. Then
$$v_iw_j-v_jw_i\equiv c(w_iw_j-w_jw_i)=0\pmod p$$
for all $1\leq i,j\leq d$. On the other hand, both products $v_iw_j$ and $v_jw_i$ lie in $\{1,\ldots,n^2\}$, so
$$|v_iw_j-v_jw_i|\leq n^2-1<p,$$
and therefore $v_iw_j=v_jw_i$ as an equality of integers. Putting $\lambda=\frac{v_1}{w_1}$, we obtain $v=\lambda w$. Writing $\lambda=\frac{r}{s}$ with coprime positive integers $r$ and $s$, we have $sv=rw$, and since $v$ and $w$ are primitive, the greatest common divisors of the coordinates of the two sides are $s$ and $r$, respectively. Hence $r=s$ and $v=w$. Since each punctured line has $p-1$ elements, it follows that $|A|=(p-1)|B|$.

Every nonprimitive vector in $\{1,\ldots,n\}^d$ has all of its coordinates divisible by some integer $k$ with $2\leq k\leq n$, and for each such $k$ there are $\lfloor\frac{n}{k}\rfloor^d$ vectors in $\{1,\ldots,n\}^d$ with this property. It follows that
$$\begin{aligned}
n^d-|B|&\leq\sum_{k=2}^n\left\lfloor\frac{n}{k}\right\rfloor^d\leq n^d\sum_{k=2}^{\infty}\frac{1}{k^d}\leq n^d\sum_{k=2}^{\infty}\frac{1}{k^2}\\
&\leq n^d\left(\frac{1}{4}+\int_2^\infty\frac{dx}{x^2}\right)=\frac{3}{4}n^d,
\end{aligned}$$
where we used $k^{-2}\leq\int_{k-1}^kx^{-2}\,dx$ for $k\geq3$. Hence $|B|\geq\frac{1}{4}n^d$. Since $\frac{p-1}{d}\geq1$ and $\lfloor x\rfloor\geq\frac{x}{2}$ for $x\geq1$, we have $n\geq\frac{1}{2}\left(\frac{p-1}{d}\right)^{\frac{1}{2}}$, and using $p-1\geq\frac{p}{2}$ we conclude that
$$|A|\geq\frac{p-1}{4}n^d\geq2^{-d-2}d^{-\frac{d}{2}}(p-1)^{\frac{d+2}{2}}\geq2^{-d-2}d^{-\frac{d}{2}}2^{-\frac{d+2}{2}}p^{\frac{d+2}{2}}=\eta_dp^{\frac{d+2}{2}}.$$
This proves \eqref{eq:primitive-box-A} when $p\geq d+1$.

Now, if $p\leq d$, we have $\frac{p-1}{d}<1$, so the integer $n$ defined above would be $0$ and the set $B$ would be empty. Thus, we take instead
$$A=\{ae_1:a\in\mathbb F_p^*\},\text{ where }e_1=(1,0,\ldots,0).$$
For $a,b\in\mathbb F_p^*$ we have $(ae_1)\cdot(be_1)=ab\neq0$, so every dot product of two elements of $A$ is nonzero. Moreover, $p\leq d$ implies $p^{\frac{d}{2}}\leq d^{\frac{d}{2}}$, and $p-1\geq\frac{p}{2}$, so that
$$|A|=p-1\geq\frac{p}{2}\geq2^{-\frac{3d+6}{2}}p=\eta_d\,d^{\frac{d}{2}}p\geq\eta_dp^{\frac{d}{2}}p=\eta_dp^{\frac{d+2}{2}}.$$
This proves \eqref{eq:primitive-box-A} when $p\leq d$. For each fixed $d$ this case concerns only the finitely many primes $p\leq d$, and it affects only the value of the constant.

Now, let
$$E=\{x\in\mathbb Z_N^d:x\bmod p\in A\}.$$
Since $p\mid N$, reduction modulo $p$ is a well-defined map from $\mathbb Z_N^d$ onto $\mathbb F_p^d$, every fiber of which has $(\frac{N}{p})^d$ elements, and it satisfies $(x\cdot y)\bmod p=(x\bmod p)\cdot(y\bmod p)$. By \eqref{eq:primitive-box-A},
$$|E|=\left(\frac{N}{p}\right)^d|A|\geq\eta_dN^dp^{-d}p^{\frac{d+2}{2}}=\eta_d\frac{N^d}{p^{\frac{d-2}{2}}},$$
and every dot product of two elements of $E$ reduces modulo $p$ to a dot product of two elements of $A$, which is nonzero. Hence $\Pi(E)\cap p\mathbb Z_N=\emptyset$.

Finally, let $d\geq3$ and $N=q=p^\ell$. Then $|E|\geq\eta_dq^dp^{-\frac{d-2}{2}}=\eta_dq^{d-\frac{d-2}{2\ell}}$ and $0\notin\Pi(E)$. If, for some $\epsilon>0$ and $C>0$, every set of more than $Cq^dp^{-\frac{d-2}{2}-\epsilon}$ elements satisfied $\Pi(E)=\mathbb Z_q$, this would contradict the existence of $E$ as soon as $p^\epsilon>\frac{C}{\eta_d}$. Thus the power of $p$ in Corollary \ref{cor:whole-ring-comparison} cannot be improved.
\end{proof}

For odd $p$, Proposition \ref{prop:primitive-box-sharpness} recovers Proposition \ref{prop:all-dim-sharpness} with the constant $\eta_d$, which depends on $d$, in place of a constant independent of $d$. The proposition also applies when $p=2$, but for fixed $d$ the set $E$ and the threshold of Corollary \ref{cor:whole-ring-comparison} are then both of order $q^d$. Taking $p=p_0(N)$ shows that the power of the least prime divisor in the whole-ring estimate cannot be improved in general.

\section{Concluding remarks}

For each divisor $M$ of $N$, the reduction of $E$ modulo $M$ carries two pieces of information. The congruence energy counts the pairs with the same reduction, and the line term counts the points whose reductions lie in a common unit orbit, with a multiplicity given by the stabilizer. Theorem \ref{thm:line-sensitive} keeps both quantities. At a fixed target the same orbits appear, now with coefficients given by Ramanujan sums. For $E=A\times A$ with $A$ a set of units the diagonal line already realizes the largest line contribution, which is why the product-set estimates of Section \ref{section:product-set} can be written entirely in terms of the one-dimensional energies $C_A(M)$.

Two different examples determine the exponents over odd prime powers. In odd dimension, translates of a totally isotropic subspace produce large sets with few dot products. For covering the whole ring in every dimension $d\geq3$, the obstruction comes already from a single target modulo $p$, since lifting a set with no orthogonal pair excludes every multiple of $p$ modulo $p^\ell$.

\section*{Acknowledgments}

Alex Iosevich acknowledges partial support from National Science Foundation grant DMS-2154232 and a Simons Fellowship in Mathematics.

\end{document}